\documentclass[11pt]{amsart}

\usepackage[margin=1in]{geometry}
\usepackage{amsmath,amssymb,amsthm}
\usepackage{enumitem}
\usepackage{xcolor}
\usepackage{tikz}
\usepackage[colorlinks=true,linkcolor=blue!55!black,citecolor=blue!55!black,urlcolor=blue!55!black]{hyperref}
\usepackage[nameinlink,capitalize]{cleveref}
\usepackage{microtype}
\usepackage{needspace}

\newtheorem{theorem}{Theorem}[section]
\newtheorem{proposition}[theorem]{Proposition}
\newtheorem{lemma}[theorem]{Lemma}
\newtheorem{corollary}[theorem]{Corollary}
\theoremstyle{definition}
\newtheorem{example}[theorem]{Example}

\newcommand{\kk}{\mathbb K}
\newcommand{\mm}{\mathfrak m}
\newcommand{\HH}{\widetilde H}
\newcommand{\CC}{\mathcal C}
\newcommand{\UU}{\mathcal U}
\newcommand{\BB}{\mathcal B}
\newcommand{\OO}{\mathcal O}

\newcommand{\cF}{\mathcal F}
\DeclareMathOperator{\del}{del}
\DeclareMathOperator{\dis}{dis}
\DeclareMathOperator{\depth}{depth}
\DeclareMathOperator{\lk}{lk}
\DeclareMathOperator{\indim}{indim}
\DeclareMathOperator{\Ass}{Ass}
\DeclareMathOperator{\sdstab}{sdstab}
\DeclareMathOperator{\dstab}{dstab}

\newcommand{\doi}[1]{\href{https://doi.org/#1}{doi:\nolinkurl{#1}}}

\title{Depth of Ordinary and Symbolic Powers of Edge Ideals}

\author{Mohammed Rafiq Namiq}
\address{Department of Mathematics, College of Science, University of Sulaimani, Sulaimani, Kurdistan Region, Iraq.}
\email{mohammed.namiq@univsul.edu.iq}

\begin{document}
	\begin{abstract}
		Let $I$ be the edge ideal of a finite simple graph $G$ on $n$ vertices in a polynomial ring $S$ over a field. For every $s\ge1$, we prove
		\[
		\operatorname{depth}S/I^s\le\operatorname{depth}S/I^{(s)}\le\operatorname{depth}S/I.
		\]
		We characterize equality in the first inequality at each exponent and in either inequality at all exponents. The difference between symbolic and ordinary depths is at most $\lfloor(s-1)n/(2s-1)\rfloor$, with optimal coefficient even for connected graphs. We also characterize the graphs for which every symbolic quotient is initially Cohen--Macaulay.
	\end{abstract}
	\maketitle
	
	\section{Introduction}
	
	Let $\kk$ be a field, let $G$ be a finite simple graph on $V=\{1,\ldots,n\}$, and let $S=\kk[x_1,\ldots,x_n]$. The edge ideal of $G$ is $I=I(G)=(x_ux_v:uv\in E(G))$. Its $s$th symbolic power is $I^{(s)}=\bigcap_C(x_v:v\in C)^s$, where $C$ ranges over the minimal vertex covers of $G$.
	
	Simis, Vasconcelos, and Villarreal~\cite{SVV} proved that $I^s=I^{(s)}$ for every $s\ge1$ if and only if $G$ is bipartite. For arbitrary $G$, Muta~\cite[Conjecture~1.6]{Muta} conjectured that $\depth S/I^s\le\depth S/I^{(s)}$ for every $s\ge1$. He proved the comparison for $s=2,3$, for all exponents when $G$ is complete multipartite, and for certain connected graphs with low ordinary depth. His examples show that the inequality fails for general squarefree monomial ideals. Muta and Terai~\cite[Theorem~4.9]{MT} proved the comparison when each connected component is bipartite or unicyclic. Our first result proves the conjecture and characterizes equality at a fixed exponent.
	
	For a graph $H$, let $S_H=\kk[x_v:v\in V(H)]$ and let $\Delta_H$ be the independence complex of $H$, so $\kk[\Delta_H]=S_H/I(H)$. Write $c(H)$ and $b(H)$ for the numbers of connected components and bipartite connected components, respectively. An isolated vertex counts in both. For $U\subseteq V$, let $G[U]$ be the induced subgraph on $U$ and let $N_G[U]$ be the union of $U$ and its neighbors. Write $\del_G(U)=G-U$ for the induced subgraph on $V\setminus U$ and set $\dis_G(U)=\del_G(N_G[U])$. We omit braces around singleton arguments. If $T\subseteq V(H)$, a $T$-join is a set of edges whose vertices of odd degree are exactly $T$. Let $\mu(H)$ be the maximum size of a minimum $T$-join as $T$ ranges over the sets admitting a $T$-join. For $s\ge1$, put
	\[
	\UU_s(G)=\{U\subseteq V:G[U]\text{ has no isolated vertices and }\mu(G[U])\le s-1\}.
	\]
	Wang and Lu~\cite[Theorem~1.1]{WL} proved
	\begin{equation}\label{eq:1}
		\depth S/I^s=\min_{U\in\UU_s(G)}
		\bigl\{b(G[U])+\depth\kk[\Delta_{\dis_G(U)}]\bigr\}.
	\end{equation}
	The graph on no vertices has component counts, join number, and depth zero. In particular, $\varnothing\in\UU_s(G)$.
	
	\begin{theorem}\label{thm:1}
		Let $I$ be the edge ideal of a finite simple graph $G$ over a field $\kk$. For every $s\ge1$,
		\[
		\depth S/I^s\le\depth S/I^{(s)}\le\depth S/I.
		\]
		Equality in the first inequality holds if and only if some minimizing set $U$ in the \hyperref[eq:1]{ordinary depth formula} induces a bipartite graph, possibly the graph on no vertices.
	\end{theorem}
	
	Nguyen and N.~V.~Trung~\cite{NT} proved the upper bound $\depth S/I^{(s)}\le\depth S/I$ for squarefree monomial ideals. For the lower bound, Proposition~\ref{prop:2} reduces the homology of a symbolic degree complex to that of a complex generated by vertex covers. \Cref{thm:5} gives a set in $\UU_s(G)$ and bounds its contribution to symbolic depth. For a bipartite minimizing set, Proposition~\ref{prop:1} constructs a multidegree on which the two face tests in Lemma~\ref{lem:1} agree.
	
	Seyed Fakhari~\cite{SF22,SF24} gave lower bounds for symbolic depth using star packings, including bounds for the second and third symbolic powers. Let $i(G)$ be the minimum cardinality of a maximal independent set of $G$ and put $d_s(G)=\depth S/I^{(s)}-\depth S/I^s$.
	
	\begin{theorem}\label{thm:2}
		For every finite simple graph $G$ on $n$ vertices, every field $\kk$ and every $s\ge1$,
		\[
		0\le d_s(G)\le
		\min\left\{i(G)-b(G),\left\lfloor\frac{(s-1)n}{2s-1}\right\rfloor\right\}.
		\]
		For every $s\ge2$, the coefficient $(s-1)/(2s-1)$ is optimal even among connected graphs.
	\end{theorem}
	
	For each $s\ge2$, the graphs obtained by attaching the same positive number of leaves to every vertex of $K_{2s-1}$ attain the bound. Example~\ref{ex:1} computes the symbolic depth for arbitrary positive leaf counts. Minh, T.~N.~Trung, and Vu~\cite[Proposition~1.2 and Theorem~1.5]{MTV} computed the depth function when each core vertex has one pendant vertex and the limiting depth when the numbers vary.
	
	We next characterize the three equalities associated with \cref{thm:1} at a single sufficiently large exponent.
	
	\begin{theorem}\label{thm:3}
		Put $N=\max\{2,n-c(G)-1\}$. For $s\ge N$, the following statements hold.
		\begin{enumerate}[label=\textup{(\roman*)},leftmargin=*]
			\item $\depth S/I^s=\depth S/I^{(s)}$ if and only if $G$ is bipartite.
			\item $\depth S/I^{(s)}=\depth S/I$ if and only if the complement of each connected component with an edge is disconnected. This condition is equivalent to $\depth S/I=c(G)$.
			\item $\depth S/I^s=\depth S/I^{(s)}=\depth S/I$ if and only if every connected component with an edge is complete bipartite.
		\end{enumerate}
		For each of \textup{(i)}--\textup{(iii)}, the depth equality holds for some $s\ge N$ if and only if it holds for infinitely many $s\ge1$, or equivalently, for every $s\ge1$. The bound $N$ in \textup{(i)} is sharp whenever $n-c(G)\ge2$.
	\end{theorem}
	
	Trung~\cite{Trung} identified the ordinary depth limit as $b(G)$, and Lam, N.~V.~Trung, and T.~N.~Trung~\cite{LTT} computed the exact ordinary depth stability index. Proposition~\ref{prop:3} gives the uniform threshold $N$ used in \cref{thm:3}. The characterization of simultaneous equality recovers the ordinary constant depth criterion of Herzog and Vladoiu~\cite{HV}. When symbolic depth is constant, Corollary~\ref{cor:2} gives
	\[
	\depth S/I^s=c(G)-\min\{s-1,c(G)-b(G)\}.
	\]
	
	For a nonzero finitely generated graded $S$-module $M$, put $\indim M=\min_{P\in\Ass_S M}\dim S/P$. Following~\cite{Nam}, we say that $M$ is \emph{initially Cohen--Macaulay} if $\depth M=\indim M$. For symbolic quotients $\indim S/I^{(s)}=i(G)$. A vertex is universal in its component if it is adjacent to every other vertex of that component.
	
	\begin{theorem}\label{thm:4}
		Write $i=i(G)$, $c=c(G)$ and $B_0=\max\{4,i-c+2\}$. The following are equivalent.
		\begin{enumerate}[label=\textup{(\roman*)},leftmargin=*]
			\item $S/I^{(s)}$ is initially Cohen--Macaulay for all $s\ge1$.
			\item $S/I^{(s)}$ is initially Cohen--Macaulay for some $s\ge B_0$.
			\item Every connected component of $G$ contains a universal vertex.
			\item $i=c$.
		\end{enumerate}
		When these conditions hold, $\depth S/I^{(s)}=c$ for every $s\ge1$.
	\end{theorem}
	
	Rinaldo, Terai, and Yoshida~\cite{RTY} showed that a symbolic quotient at an exponent $s\ge3$ is Cohen--Macaulay precisely when $G$ is a disjoint union of complete graphs. For initial Cohen--Macaulayness, \cref{thm:4} gives the universal vertex criterion, and Corollary~\ref{cor:3} shows that $B_0$ is optimal for each pair $i>c\ge1$. Under the same criterion all ordinary quotients are initially Cohen--Macaulay, with initial dimensions given by Proposition~\ref{prop:4}.
	
	Minh, T.~N.~Trung, and Vu~\cite{MTV} bounded the symbolic depth limit by the bipartite connectivity number. Their proposed formula using restricted bipartite connectivity was disproved by Muta and Terai~\cite{MT}. \Cref{thm:7} gives an exact formula for the limiting difference in terms of independent sets of maximum weight. Proposition~\ref{prop:5} computes the first exponent with symbolic depth $c(G)$ when this value is attained, refining the limiting depth one criterion of Hien, Lam, and N.~V.~Trung~\cite{HLT}.
	
	Sections~\ref{sec:1} and~\ref{sec:2} give the degree complex and vertex cover arguments for the comparison in \cref{sec:3}. Sections~\ref{sec:4}, \ref{sec:5}, and~\ref{sec:6} prove the sharp bound, the equality classifications, and the initial Cohen--Macaulay criterion, respectively. Finally, \cref{sec:7} studies the eventual depth difference and the index of symbolic depth stability.
	
	\section{Degree complexes and vertex covers}\label{sec:1}
	
	We first describe the degree complexes of ordinary and symbolic powers in terms of matchings and vertex covers.
	
	We use $\mathbb N=\{0,1,\ldots\}$. For each graph $H$, depth is computed over $S_H$ at its homogeneous maximal ideal $\mm$. Isolated vertices count as bipartite components. We write $N_H(U)=\bigcup_{v\in U}N_H(v)$ and $N_H[U]=U\cup N_H(U)$. We identify an edge with its set of endpoints. Let $\Delta_H$ be the independence complex of $H$, so $\kk[\Delta_H]=S_H/I(H)$, and let $\cF(H)$ denote its facets. Write $\alpha(H)$ for the independence number. For $U\subseteq V(H)$, $U$ is a vertex cover if and only if $V(H)\setminus U\in\Delta_H$. Thus the minimum cover size is $\tau(H)=|V(H)|-\alpha(H)$. We write $\nu(H)$ for the matching number and $\chi(H)$ for the chromatic number.
	
	For $F\subseteq V$ put $P_F=(x_v:v\in V\setminus F)$. Since the minimal vertex covers of $G$ are the complements of the sets $F\in\cF(G)$, $I^{(s)}=\bigcap_{F\in\cF(G)}P_F^s$. For a monomial ideal $J\subseteq S$ and $a\in\mathbb N^V$, write $x^a=\prod_{v\in V}x_v^{a_v}$ and set
	\[
	\Delta_a(J)=\{X\subseteq V:x^a\notin JS_X\},
	\qquad S_X=S[x_v^{-1}:v\in X].
	\]
	We take reduced homology over $\kk$ with augmented chains. The void complex has zero homology in all degrees, whereas $\{\varnothing\}$ has a copy of $\kk$ in degree $-1$ only. For a simplicial complex $\Delta$, set $\lk_\Delta F=\{X\in\Delta:X\cap F=\varnothing,\ X\cup F\in\Delta\}$. If $F\notin\Delta$, the link is void.
	
	For $z\in\mathbb Z^V$ put $F=\{v:z_v<0\}$ and $a=z^+$, its coordinatewise positive part. Takayama's formula~\cite{Tak} gives
	\begin{equation}\label{eq:2}
		H^j_{\mm}(S/J)_z\ne0
		\quad\Longleftrightarrow\quad
		\HH_{j-|F|-1}(\lk_{\Delta_a(J)}F)\ne0 .
	\end{equation}
	Indeed, only localizations at $X\supseteq F$ occur in degree $z$ in the \v Cech complex. The summand has dimension one if and only if $X\in\Delta_a(J)$. Removing $F$ from the indexing sets gives the augmented cochain complex of the link with the indicated shift. Over a field, reduced homology and cohomology detect the same nonvanishing.
	
	For $J=I$, the face test is $X\in\Delta_a(I)$ if and only if $X\cup\operatorname{supp}(a)$ is independent. If $a_v>0$, then $v\notin F$ and $X\in\lk_{\Delta_a(I)}F$ implies $X\cup\{v\}\in\lk_{\Delta_a(I)}F$. Thus a nonvoid link is a cone, and \eqref{eq:2} gives vanishing in every such multidegree. The remaining multidegrees have $a=0$ and $\Delta_0(I)=\Delta_G$. Hence the link formula for depth is
	\begin{equation}\label{eq:3}
		\depth S/I=\min\{|F|+h+1:F\in\Delta_G,\
		\HH_h(\lk_{\Delta_G}F)\ne0\}.
	\end{equation}
	The same link formula holds for the Stanley--Reisner ring of any nonvoid simplicial complex.
	In particular, $\depth\kk[\Delta_H]\ge1$ whenever $V(H)\ne\varnothing$. If $H=H_1\sqcup\cdots\sqcup H_m$, tensoring minimal free resolutions over $\kk$ and applying the Auslander--Buchsbaum formula gives $\depth\kk[\Delta_H]=\sum_i\depth\kk[\Delta_{H_i}]$.
	For a graph $H$ on at least two vertices, \eqref{eq:3} gives $\depth\kk[\Delta_H]=1$ exactly when its independence complex is disconnected. Indeed, a witness of depth one either gives nonzero $\HH_0(\Delta_H)$ directly or comes from a singleton facet. Such a facet is a connected component of the complex. The connected components of $\Delta_H$ are those of the complement of $H$ because its edges are exactly the edges of that complement. A singleton graph has depth one.
	
	For $v\in V(H)$, the vertex exact sequence is
	\[
	0\longrightarrow\kk[\Delta_{\dis_H(v)}][x_v](-1)
	\xrightarrow{\ \cdot x_v\ }\kk[\Delta_H]
	\longrightarrow\kk[\Delta_{\del_H(v)}]\longrightarrow0.
	\]
	Indeed, the left term before the shift is $S_H/(I(H):x_v)$ and the right term is $S_H/(I(H),x_v)$. The depth lemma gives
	\[
	\depth\kk[\Delta_H]\ge\min\{1+\depth\kk[\Delta_{\dis_H(v)}],\,\depth\kk[\Delta_{\del_H(v)}]\}.
	\]
	
	We next express the face conditions of degree complexes in terms of matchings and vertex covers. Let $P=G^a$ be the parallelization obtained by replacing $v$ by $a_v$ independent copies, with all possible edges between copies of adjacent labels. A label of weight zero has no copies. Let $A_X$ be the set of copies with labels in $N_G(X)$. For a graph $Q$ define
	\[
	\CC_k(Q)=\{T\subseteq V(Q): T\subseteq C\text{ for a vertex cover }C
	\text{ with } |C|\le k\}.
	\]
	The covers in this definition may have any cardinality at most $k$. For $A\subseteq V$, write $a(A)=\sum_{v\in A}a_v$. Angle brackets around a family of sets denote the simplicial complex generated by that family.
	
	\begin{lemma}\label{lem:1}
		Let $a\in\mathbb N^V$, $s\ge1$, and $P=G^a$. For every independent set $X\subseteq V$, with $A_X$ the copies in $P$ of the vertices in $N_G(X)$, one has
		\begin{align*}
			X\in\Delta_a(I^s)&\ \Longleftrightarrow\
			|A_X|+\nu(\del_P(A_X))\le s-1,\\
			X\in\Delta_a(I^{(s)})&\ \Longleftrightarrow\
			|A_X|+\tau(\del_P(A_X))\le s-1
			\ \Longleftrightarrow\ A_X\in\CC_{s-1}(P).
		\end{align*}
		Neither complex has a face containing an edge. If $P$ is bipartite the two complexes coincide.
	\end{lemma}
	\begin{proof}
		An edge in $X$ gives $IS_X=S_X$. For independent $X$, put $H=\dis_G(X)$. In $S_X$ we have
		\[
		IS_X=(x_y:y\in N_G(X))S_X+I(H)S_X.
		\]
		The first summand contributes at most $a(N_G(X))=|A_X|$ variable factors to $x^a$, and all those factors can be used. A product of edge factors from $I(H)$ divides $x^a$ exactly when distinct copies of the edge endpoints can be assigned to its factors. The largest such product has $\nu(\del_P(A_X))$ factors, since the copies of vertices of $X$ are isolated in $\del_P(A_X)$. The two bounds can be attained simultaneously on disjoint sets of variables, so
		\[
		x^a\in I^sS_X\iff |A_X|+\nu(\del_P(A_X))\ge s.
		\]
		
		For symbolic powers, localization leaves the factors indexed by maximal independent sets $F\supseteq X$. Membership in $P_F^sS_X$ is equivalent to $a(V\setminus F)\ge s$. Therefore
		\[
		\Delta_a(I^{(s)})=\langle F\in\cF(G):a(V\setminus F)\le s-1\rangle .
		\]
		A cover disjoint from $X$ contains $N_G(X)$, and its remaining vertices cover $H$. Minimizing over all such covers gives the same weight as minimizing over the minimal ones, since the weights are nonnegative. The minimum weight of a cover of $H$ is the minimum cover size of its parallelization. In one direction, take all copies of the vertices of a cover of $H$. In the other, given a cover of the parallelization take the labels whose copies all lie in it, including labels of weight zero. These labels cover $H$, since an uncovered edge would otherwise have a copy with neither endpoint in the cover. Hence the minimum weight of a cover disjoint from $X$ is
		\[
		a(N_G(X))+\tau(\del_P(A_X))=|A_X|+\tau(\del_P(A_X)).
		\]
		This is also the minimum size of a cover of $P$ containing $A_X$. The symbolic face test follows, and K\H{o}nig's theorem gives $\nu(\del_P(A_X))=\tau(\del_P(A_X))$ when $P$ is bipartite.
	\end{proof}
	
	To pass from the homology of a degree complex to that of an induced subgraph, we use a poset lemma of Wang and Lu. For a finite poset $\mathcal X$, let $\OO(\mathcal X)$ be its order complex, including the empty chain.
	
	\begin{lemma}[{\cite[Lemma~4.1]{WL}}]\label{lem:2}
		Let $\mathcal X,\mathcal Y$ be finite posets, with $\mathcal Y$ having a least element, and let $f:\mathcal X\to\mathcal Y$ be order preserving. For $T\in\mathcal Y$ put $\mathcal Y_{\le T}=\{Y\in\mathcal Y:Y\le T\}$ and $\mathcal Y_{>T}=\{Y\in\mathcal Y:Y>T\}$. If $\HH_h(\OO(\mathcal X))\ne0$, there are $T\in\mathcal Y$ and $p\ge0$ such that
		\[
		\HH_{h-p}\big(\OO(f^{-1}(\mathcal Y_{\le T}))\big)\ne0,\qquad
		\HH_{p-1}\big(\OO(\mathcal Y_{>T})\big)\ne0 .
		\]
	\end{lemma}
	Two further results of Wang and Lu will be used to construct degree complexes with nonzero homology. A positive parallelization has at least one copy of every vertex. Recall that a graph is factor-critical if deleting any vertex leaves a graph with a perfect matching, and that a connected graph is matching covered if every edge lies in a perfect matching.
	
	\begin{lemma}[{\cite[Lemma~3.5]{WL}}]\label{lem:3}
		Let $Q$ be connected with at least one edge. The matching numbers attained by positive parallelizations of $Q$ that are matching covered if $Q$ is bipartite and factor-critical otherwise are exactly the integers $t\ge\mu(Q)$.
	\end{lemma}
	
	\begin{proposition}[{\cite[Lemma~4.3]{WL}}]\label{prop:1}
		Let $s\ge1$ and $U\subseteq V$. Suppose that $G[U]$ has no isolated vertices and $\mu(G[U])\le s-1$. There exists $z\in\mathbb Z^V$ with $\operatorname{supp}(z^+)=U$ such that
		\[
		H^{b(G[U])+\depth\kk[\Delta_{\dis_G(U)}]}_{\mm}(S/I^s)_z\ne0.
		\]
		In particular, $\depth S/I^s\le b(G[U])+\depth\kk[\Delta_{\dis_G(U)}]$.
	\end{proposition}
	\begin{proof}
		Choose a face $F$ of $\Delta_{\dis_G(U)}$ and an integer $j$ with $\HH_j(\lk_{\Delta_{\dis_G(U)}}F)\ne0$ and $|F|+j+1=\depth\kk[\Delta_{\dis_G(U)}]$. Wang and Lu~\cite[Lemma~4.3]{WL} construct a weight vector $a$ of support $U$ for which the same link in $\Delta_a(I^s)$ has nonzero homology in degree $j+b(G[U])$. Since $F\cap U=\varnothing$, the positive part of $a-\mathbf1_F$ is $a$. Now \eqref{eq:2} gives nonvanishing in cohomological degree $|F|+j+b(G[U])+1$.
	\end{proof}
	
	\section{Homology of complexes generated by vertex covers}\label{sec:2}
	
	For a graph without isolated vertices, the complex $\CC_k(Q)$ is generated by the vertex covers of size at most $k$. Its homology enters the proof of the lower bound for symbolic depth.
	
	For a graph $Q$, let $\gamma(Q)=\sum_D(\chi(D)-1)$, where $D$ runs through its connected components. Thus $\gamma(Q)\ge c(Q)$ if $Q$ has no isolated vertices, and equality holds precisely when $Q$ is bipartite.
	
	\begin{theorem}\label{thm:5}
		Let $Q$ be a graph without isolated vertices and $k,p\ge0$ be integers. If $\CC_k(Q)$ has nonzero reduced homology in degree $p-1$ over $\kk$, then
		\[
		\mu(Q)\le k\qquad\text{and}\qquad p\ge\gamma(Q).
		\]
	\end{theorem}
	
	The bound on $\mu$ is the vertex cover analogue of~\cite[Corollary~3.4]{WL}. We prove it by ordering the generating simplices using a vertex order from the decomposition by signed distances of $Q$. In this order, when $k<\mu(Q)$, each new simplex meets the preceding union in a cone. The chromatic bound follows from the nerve of the cover simplices.
	
	For the bound on $\mu$, first let $Q$ be connected and nonempty. Choose a minimum $T$-join $J$ of cardinality $\mu(Q)$ and a vertex $r$. Subdivide each edge of $Q$ once to obtain $\widehat Q$. For $F\subseteq E(Q)$ let $\widehat F$ consist of the two halves of every edge in $F$. Give the edges of $\widehat J$ weight $-1$ and all other edges weight $+1$. A negative cycle in $\widehat Q$ would project to a cycle whose symmetric difference with $J$ gives a smaller $T$-join. Hence every cycle has nonnegative weight.
	
	Let $\lambda(x)$ be the minimum weight of a simple $r$--$x$ path in $\widehat Q$. If $M$ is a set of vertices, let $\partial M$ denote the edges with exactly one endpoint in $M$. Seb\H{o}'s distance theorem~\cite[Theorem~3.1]{Sebo} gives $\lambda(r)=0$ and $|\lambda(x)-\lambda(y)|=1$ for $xy\in E(\widehat Q)$. For each integer $j$ and each component $M$ of $\widehat Q[\lambda\le j]$, it also gives
	\[
	|\partial M\cap\widehat J|=\mathbf1_{r\notin M}.
	\]
	
	\begin{lemma}\label{lem:4}
		For the signed subdivision just defined, $\ell(v)=-\lambda(v)/2$ is a nonnegative integer for each original vertex $v$. It satisfies $\ell(r)=0$ and $|\ell(u)-\ell(v)|\le1$ on $E(Q)$.
		
		For $i\ge0$, let $D$ be a component of $Q[\ell\ge i]$ and let $L_D=\{v\in V(D):\ell(v)=i\}$. Call the components obtained from $D$ by deleting all edges within $L_D$ the \emph{parts} of $D$. Every part meets $L_D$. Restriction to the original vertices gives the correspondences
		\[
		\begin{array}{c@{\ \longleftrightarrow\ }l}
			\text{components of }\widehat Q[\lambda\le -2i+1]
			& \text{components of }Q[\ell\ge i],\\
			\text{components of }\widehat Q[\lambda\le -2i]
			& \text{parts of those components}.
		\end{array}
		\]
	\end{lemma}
	\begin{proof}
		For an even set $W\subseteq V(Q)$, let $m(W)$ be the size of a minimum $W$-join. For $v\ne r$, changing $J$ along an $r$--$v$ path gives $m(T\triangle\{r,v\})-|J|\le\lambda(v)/2$. Conversely, if $J_v$ is a minimum join for $T\triangle\{r,v\}$, then $J\triangle J_v$ decomposes into a simple $r$--$v$ path and cycles. The cycles have nonnegative signed weight in $Q$, with signs $-1$ on $J$. Therefore
		\[
		\lambda(v)/2=m(T\triangle\{r,v\})-|J|\le0,
		\]
		where the last inequality uses $|J|=\mu(Q)$. This proves the assertions about $\ell$, using the distance difference of one along each half of an edge.
		
		If the endpoints of an original edge have equal distance $j$, its midpoint has distance $j+1$. A midpoint of distance $j-1$ would be an isolated component of $\widehat Q[\lambda\le j-1]$, with cut count zero or two in Seb\H{o}'s cut formula, whereas the required count is one. For endpoints of different distances the midpoint has the intermediate value. Thus at threshold $-2i+1$ every edge between original vertices of level at least $i$ retains its midpoint. At threshold $-2i$ precisely the midpoints of edges within $L_D$ are removed. Any remaining midpoint with only one original endpoint present is pendant, and no midpoint is present with both endpoints absent. This proves the two correspondences. A path from a vertex of a part toward $r$ stays in that part up to its first vertex of level $i$. Hence each part meets $L_D$.
	\end{proof}
	
	For a component $D$ at level $i$, denote its component in the subdivision at threshold $-2i+1$ by $\widehat D$. For a part $P$ of $D$, denote its component at threshold $-2i$ by $\widehat P$. The pair $(i,D)$ indexes these data, even if the same vertex set occurs at distinct levels. For an edge set $F\subseteq E(Q)$, denote by $a_D(F)$ the number of its edges joining $L_D$ to level $i-1$, with $a_D(F)=0$ at $i=0$, and by $t_D(F)$ the number of its edges within $L_D$. The midpoint rule in Lemma~\ref{lem:4} gives
	\[
	\begin{aligned}
		|\partial\widehat D\cap\widehat F|&=a_D(F),\\
		\sum_{P\text{ part of }D}|\partial\widehat P\cap\widehat F|
		&=a_D(F)+2t_D(F).
	\end{aligned}
	\]
	An edge to level $i-1$ contributes once to each line. An edge within $L_D$ contributes both halves to the second line, even if its ends belong to the same part.
	
	\begin{lemma}\label{lem:5}
		With the levels and parts in Lemma~\ref{lem:4}, let $h_D=t_D(J)$. Then $D$ has $2h_D+1$ parts and
		\[
		\mu(Q)=\sum_D h_D+\#\{(i,D):i>0\}.
		\]
	\end{lemma}
	\begin{proof}
		Let $m_D$ be the number of parts. By Seb\H{o}'s cut formula, $\widehat D$ has cut count $\mathbf1_{i>0}$, and the parts have total cut count $m_D-\mathbf1_{i=0}$. Substitution in the two cut identities gives
		\[
		a_D(J)=\mathbf1_{i>0},\qquad
		m_D-\mathbf1_{i=0}=\mathbf1_{i>0}+2t_D(J).
		\]
		Every edge of $J$ is counted once by the terms $a_D(J)$ and $t_D(J)$, according to whether its endpoints have different levels or equal levels. Summing proves the sum formula in Lemma~\ref{lem:5}.
	\end{proof}
	
	\begin{lemma}\label{lem:6}
		For a component $D$ from Lemma~\ref{lem:4}, form a graph $H_D$ whose vertices are the parts of $D$. Two distinct parts are adjacent if an edge of $Q$ joins them. For every part $P_*$, the graph $\del_{H_D}(P_*)$ has a perfect matching. Thus $H_D$ is factor-critical.
	\end{lemma}
	\begin{proof}
		Fix $D$ at level $i$, put $j=-2i$, and choose $x\in P_*\cap L_D$. If $R$ is an $r$--$x$ path of minimum weight in $\widehat Q$, then $\widehat{J'}=\widehat J\triangle E(R)$ for an edge set $J'$ of $Q$, since $R$ uses either both halves of a subdivided edge or neither. Moreover
		\[
		|\widehat{J'}|=|\widehat J|+j.
		\]
		
		Use the cuts $\partial M$ of the components $M$ of $\widehat Q[\lambda\le q]$, for $\min\lambda\le q\le0$, keeping the original distance function. They partition the edges of $\widehat Q$. Indeed, an edge with distances $q,q+1$ lies in exactly the cut indexed by its lower endpoint's component at threshold $q$. The largest distance in the subdivision is at most one by Lemma~\ref{lem:4} and its midpoint rule.
		
		Let $\epsilon_{q,M}$ be the parity, in $\{0,1\}$, of $|\partial M\cap\widehat{J'}|$. The path toggles parity precisely when $M$ contains exactly one of $r,x$. Equivalently, $\epsilon_{q,M}=\mathbf1_{x\notin M}$. At thresholds $j\le q<0$ the component of $x$ changes from parity one to zero. Below $j$ there is no change. At zero the two parity changes cancel in the sum if the endpoints belong to different components, and otherwise there is no change. Thus
		\[
		\sum_{q,M}\epsilon_{q,M}
		=|\widehat J|+j
		=|\widehat{J'}|
		=\sum_{q,M}|\partial M\cap\widehat{J'}|.
		\]
		Each count is at least its parity, so every count equals its parity.
		
		At threshold $j$, the cut of $\widehat P_*$ now has count zero and all the other part cuts have count one. At threshold $j+1$ the cut of $\widehat D$ has count zero. For $i>0$ these follow from the parity changes just described. For $i=0$, the zero count moves from the part of $r$ to the part of $x$, and $\widehat D=\widehat Q$. Hence $a_D(J')=0$ by the two cut identities. The only remaining incidences at the parts come from edges within $L_D$. An edge of $J'$ within a single part would contribute two incidences to its cut, which is impossible. The edges of $J'$ within $L_D$ therefore pair all parts other than $P_*$, giving a perfect matching of $\del_{H_D}(P_*)$.
	\end{proof}
	
	We now use these levels to order independent sets. Let $Q$ be a nonempty graph on $n$ vertices without isolated vertices. Apply Lemmas~\ref{lem:4}, \ref{lem:5}, and \ref{lem:6} to its connected components. Order the vertices $v_1,\ldots,v_n$ with larger levels first, breaking ties arbitrarily. Give them positive weights
	\[
	w(v_j)=1-2^{j-n-1},\qquad w(X)=\sum_{v\in X}w(v).
	\]
	Since $\sum_{j=1}^n2^{j-n-1}=1-2^{-n}<1$ and $2^{j-n-1}>\sum_{h<j}2^{h-n-1}$, distinct subsets have distinct weights, $|X|>|Y|$ implies $w(X)>w(Y)$, and for $|X|=|Y|$ the last vertex of $X\triangle Y$ determines the larger weight. In particular,
	\[
	|X|=|Y|,\quad \ell(x)>i\ (x\in X),\quad \ell(y)\le i\ (\text{some }y\in Y)\quad\Longrightarrow\quad w(X)>w(Y).
	\]
	
	Fix an independent set $A$, put $B=V(Q)\setminus A$, and let $N_A(Y)=N_Q(Y)\cap A$. On $B$ consider the simplicial complex
	\[
	\BB_A=\{Y\subseteq B:A\text{ is the independent set of largest weight
		in }Q[A\cup Y]\}.
	\]
	For independent $Z\subseteq Y$, the heaviest independent set meeting $B$ exactly in $Z$ is $(A\setminus N_A(Z))\cup Z$. Thus
	\[
	Y\in\BB_A\iff w(Z)<w(N_A(Z))\quad\text{for every nonempty independent }Z\subseteq Y.
	\]
	In particular, if $Y\in\BB_A$ is independent, then $|N_A(Y)|\ge|Y|$.
	
	A minimal nonface $D'$ of $\BB_A$ must itself be independent. Indeed, any independent subset witnessing failure of the weight test is already a nonface. Minimality and distinctness of weights give
	\[
	w(D')>w(N_A(D')),\qquad
	w(Z)\leq w(N_A(Z))\quad(Z\subsetneq D').
	\]
	In particular, for every nonempty $W\subseteq D'$ we have
	\[
	w(W)>w\bigl(N_A(D')\setminus N_A(D'\setminus W)\bigr),
	\]
	by subtracting the second inequality for $Z=D'\setminus W$ from the first and using $N_A(Z)\subseteq N_A(D')$.
	
	\begin{lemma}\label{lem:7}
		Let $Q$ be a nonempty graph without isolated vertices, with levels and weights as above. Let $A$ be independent, $B=V(Q)\setminus A$, and $\BB_A$ the complex of sets $Y\subseteq B$ for which $A$ maximizes the weight of independent sets in $Q[A\cup Y]$. If $|B|<\mu(Q)$, then there is a vertex $v\in B$ such that $Y\cup\{v\}\in\BB_A$ for every $Y\in\BB_A$.
	\end{lemma}
	\begin{proof}
		Suppose that $\BB_A$ has no cone vertex. We count the vertices of $B$ at each level, using the children of its parts to account for the terms in the join number. For each $b\in B$ there is a face $Y$ with $Y\cup\{b\}$ a nonface. Any minimal nonface contained in $Y\cup\{b\}$ contains $b$, since all subsets of $Y$ are faces. It suffices to show that $|B|\ge\mu(Q)$.
		
		For each component $D$ of $Q[\ell\ge i]$ at level $i$, set $z_D=\mathbf1_{L_D\subseteq A}$. For a part $S$ of $D$, let $L_S=S\cap L_D$ and call the components $C$ at level $i+1$ contained in $S$ its children. Deleting the edges within $L_D$ preserves all paths in $Q[\ell\ge i+1]$, so
		\[
		S=L_S\sqcup\bigsqcup_{C\text{ child of }S}C,
		\qquad N_Q(C)\setminus C\subseteq L_S.
		\]
		Indeed $|\ell(u)-\ell(v)|\le1$ on edges, and an edge leaving $C$ joins $L_C$ to $L_S$. Such an edge exists for every child, by connectedness of the original component.
		
		\smallskip
		\noindent\emph{Counting within one part.} Fix $S$, let $M=B\cap L_S$, and let $\mathcal T$ consist of the children $C$ of $S$ with $z_C=1$. For a subfamily $\mathcal R$ of $\mathcal T$, let $M(\mathcal R)$ be the vertices in $M$ adjacent to some child in $\mathcal R$. Every edge leaving such a child ends in $M$ by independence of $A$. We claim that
		\[
		|M(\mathcal R)|\ge|\mathcal R|+1
		\qquad(\varnothing\ne\mathcal R\subseteq\mathcal T).
		\]
		Suppose there is a counterexample $\mathcal R$ of smallest cardinality. Since each child has an edge leaving it, $M(\mathcal R)\ne\varnothing$. Choose $b\in M(\mathcal R)$ and a minimal nonface $D'$ containing $b$. Put $K=D'\cap M(\mathcal R)$, and let $\mathcal R'$ be the children in $\mathcal R$ adjacent to $K$. It is nonempty. Remove from $D'$ the set
		\[
		W=K\ \cup\ \bigcup_{C\in\mathcal R'}(D'\cap C).
		\]
		Write $P_C=N_A(D')\cap C$ for $C\in\mathcal R'$ and put $P=\bigcup_{C\in\mathcal R'}P_C$. For $C\in\mathcal R'$ every vertex of $D'$ with a neighbor in $C$ belongs to $W$. Indeed, those inside $C$ belong to $D'\cap C$, while those outside belong to $D'\cap M(\mathcal R)=K$ by the description of the edges leaving $C$. Thus
		\[
		P\subseteq N_A(D')\setminus N_A(D'\setminus W),
		\qquad w(P)<w(W)
		\]
		by the inequality for minimal nonfaces proved above.
		
		For $C\in\mathcal R'$ the set $Y=D'\cap C$ is an independent face of $\BB_A$, since it omits $b$. It misses $L_C$ because $L_C\subseteq A$. Thus every vertex of $Y$ has level at least $i+2$, and all its neighbors lie in $C$. We have $|N_A(Y)|\ge |Y|$. If equality holds, $N_A(Y)$ misses $L_C$. This is immediate for $Y=\varnothing$, and otherwise a neighbor at level $i+1$ would give $w(Y)>w(N_A(Y))$ by the rule for ties, contrary to the face condition. Now $P_C$ contains $N_A(Y)$ as well as a vertex of $N_Q(K)\cap L_C$, since $C\in\mathcal R'$ and $L_C\subseteq A$. If $|N_A(Y)|=|Y|$, this last vertex is additional. If $|N_A(Y)|>|Y|$, the first set alone suffices. Hence $|P_C|\ge |D'\cap C|+1$. The children are disjoint. Summing yields
		\[
		|P|\ \geq\ |W|-|K|+|\mathcal R'|.
		\]
		If $|K|\leq|\mathcal R'|$ then $|P|\geq|W|$. Strict inequality contradicts $w(P)<w(W)$ by cardinality. In case of equality, every vertex of $P$ has level greater than $i$ and $W$ contains $b$ at level $i$. The rule for sets of equal cardinality again gives $w(P)>w(W)$. Consequently $|K|\geq|\mathcal R'|+1$.
		
		No member of $\mathcal R\setminus\mathcal R'$ is adjacent to $K$. Thus $M(\mathcal R)$ contains the disjoint sets $K$ and $M(\mathcal R\setminus\mathcal R')$. The latter has size at least $|\mathcal R\setminus\mathcal R'|$, trivially for the empty family and by minimality of $\mathcal R$ otherwise. Hence
		\[
		|M(\mathcal R)|\ge |\mathcal R'|+1+
		|\mathcal R\setminus\mathcal R'|=|\mathcal R|+1,
		\]
		a contradiction. This proves the claim.
		
		If $M$ is empty, then $\mathcal T$ is empty. Otherwise the claim, or just $|M|\ge1$ when $\mathcal T$ is empty, gives
		\[
		|B\cap L_S|\ge \mathbf1_{M\ne\varnothing}
		+\sum_{C\text{ child of }S}z_C .
		\]
		
		\smallskip
		\noindent\emph{Summing over the levels.} The parts $S$ with $L_S\subseteq A$ form an independent set in $H_D$. If $h_D>0$, factor-criticality gives $\alpha(H_D)\le h_D$. Delete a vertex outside a maximum independent set and use a perfect matching of the remaining $2h_D$ vertices. Hence at least $h_D+1$ parts have $B\cap L_S\ne\varnothing$. If $h_D=0$, their number is $1-z_D$. Thus
		\[
		|B\cap L_D|\ge h_D+1-z_D+
		\sum_{C\text{ child of a part of }D}z_C .
		\]
		Since $V(Q)=\bigsqcup_D L_D$ and each nonroot component occurs as a child exactly once, summation gives
		\[
		|B|\ge \sum_D h_D+\#\{(i,D):i>0\}
		+\sum_{D\text{ root}}(1-z_D)\ge\mu(Q).
		\]
		The last step uses the sum formula in Lemma~\ref{lem:5} separately on each component. The invariant $\mu$ adds over components because the terminal sets can be chosen independently and the minimum join sizes add.
	\end{proof}
	
	\begin{proof}[Proof of \cref{thm:5}]
		If $Q$ is empty, then $\CC_k(Q)=\{\varnothing\}$ and $\mu(Q)=\gamma(Q)=0$, so the assertion holds. Assume $Q$ is nonempty. Suppose first that $k<\mu(Q)$ and use the weights chosen before Lemma~\ref{lem:7}. If $\CC_k(Q)$ is void there is nothing to prove. For every $T\subseteq V(Q)$ let $A(T)$ be the unique independent set of largest weight in $\del_Q(T)$. The defining cover condition is equivalent to $|A(T)|\geq n-k$, since complements of covers are independent and weight maximization first maximizes cardinality.
		
		Order the distinct sets $A(T)$, $T\in\CC_k(Q)$, by $w(A_1)>\cdots>w(A_m)$. For $B_i=V(Q)\setminus A_i$ we have $|B_i|\le k$, $A(B_i)=A_i$, and $\CC_k(Q)=\bigcup_i2^{B_i}$, where $2^{B_i}$ is the simplex on $B_i$. Set
		\[
		K_0=\varnothing,\qquad K_i=\bigcup_{j=1}^i2^{B_j}
		\quad(1\le i\le m),
		\]
		where $K_0$ is void. Then $K_m=\CC_k(Q)$, since any face $T$ with $A(T)=A_i$ is contained in $B_i$.
		
		For $T\subseteq B_i$, the set $A_i$ is independent in $\del_Q(T)$, so $A(T)=A_j$ for some $j\le i$. Moreover, $j<i$ if and only if $T\subseteq B_l$ for some $l<i$. Thus
		\[
		T\notin K_{i-1}\quad\Longleftrightarrow\quad A(T)=A_i
		\quad\Longleftrightarrow\quad B_i\setminus T\in\BB_{A_i},
		\]
		where the last equivalence uses $\del_Q(T)=Q[A_i\cup(B_i\setminus T)]$.
		
		Since $|B_i|\le k<\mu(Q)$, Lemma~\ref{lem:7} gives a cone vertex $v_i$ of $\BB_{A_i}$. For each $Y\subseteq B_i$, $Y\in\BB_{A_i}\iff Y\cup\{v_i\}\in\BB_{A_i}\iff Y\setminus\{v_i\}\in\BB_{A_i}$. Taking complements in $B_i$ yields the same equivalences for membership in $K_{i-1}\cap2^{B_i}$.
		
		Since $B_1\ne\varnothing$, $\HH_q(K_1)=0$ for all $q$. For $i>1$, the intersection $K_{i-1}\cap2^{B_i}$ contains $\varnothing$ and is a cone on $v_i$. Mayer--Vietoris gives
		\[
		\HH_q(K_i)\cong\HH_q(K_{i-1})\cong\cdots\cong\HH_q(K_1)=0.
		\] This proves $k\ge\mu(Q)$.
		
		For the bound on $p$, suppose first that $Q$ is connected and $\CC_k(Q)$ is nonvoid. Put $r=\chi(Q)-1$. For any family $B_1,\ldots,B_l$ of generating covers with $1\le l\le r$, we have $\bigcap_{i=1}^lB_i\ne\varnothing$: otherwise their independent complements cover $V(Q)$, giving $\chi(Q)\le l\le r$. The simplices on the covers have intersections that are simplices whenever they have a common vertex. The nerve theorem identifies the reduced homology of $\CC_k(Q)$ with that of the nerve, which contains the full $(r-1)$-skeleton of a simplex. Its reduced homology therefore vanishes in degrees $q<r-1$.
		
		For a disconnected graph $Q$, assume that $\CC_k(Q)$ is nonvoid. Let $Q_1,\ldots,Q_c$ be the components and put $\tau_j=\tau(Q_j)$. The cover size splits over the components, giving a union of joins on disjoint vertex sets
		\[
		\CC_k(Q)=
		\bigcup_{\substack{k_j\geq\tau_j\\ \sum_j k_j\leq k}}
		\CC_{k_1}(Q_1)*\cdots *\CC_{k_c}(Q_c).
		\]
		Intersections of nonempty subfamilies are joins of the same type, obtained by coordinatewise minima of the $k_j$. The connected case and the join formula give vanishing below degree $\sum_j\gamma(Q_j)-1=\gamma(Q)-1$ for every such intersection. Induct on the number of terms, using the same vanishing condition on all intersections. Write the union as $X\cup Y$, with $Y$ its last term. The complex $X\cap Y$ is the union of the intersections of $Y$ with the earlier terms, and every intersection of these terms again satisfies the vanishing condition. Thus, for $q<\gamma(Q)-1$, induction gives $\HH_q(X)=\HH_q(Y)=\HH_{q-1}(X\cap Y)=0$. Hence $\HH_q(X\cup Y)=0$ by Mayer--Vietoris, proving $p\ge\gamma(Q)$.
	\end{proof}
	
	\section{Comparison of ordinary and symbolic depths}\label{sec:3}
	
	The main step is to pass from a degree complex of a symbolic power to the independence complex of a residual graph and to a bounded vertex cover complex. This uses the poset lemma in Lemma~\ref{lem:2}.
	
	The next proposition adapts the method of \cite[Lemma~4.2]{WL} to symbolic powers. The change from matchings to covers in Lemma~\ref{lem:1} leads to the complex $\CC_k(Q)$.
	
	\begin{proposition}\label{prop:2}
		Let $s\ge1$, $h\ge-1$, $a\in\mathbb N^V$, and $F\subseteq V$ with $a|_F=0$. Let $P=G^a$ be the parallelization of $G$ at $a$. If $\HH_h(\lk_{\Delta_a(I^{(s)})}F)\ne0$, then there exist $T\subseteq V(P)$ and $p\ge0$ with $|T|\le s-1$. Write $Q=\del_P(T)$, let $U$ consist of the labels represented in $Q$, and set $k=s-1-|T|$. The choices satisfy
		\[
		\HH_{h-p}(\lk_{\Delta_{\dis_G(U)}}F)\ne0,\qquad
		\HH_{p-1}(\CC_k(Q))\ne0 .
		\]
		Moreover, $G[U]$ has no isolated vertices and $\mu(G[U])\le\mu(Q)$.
	\end{proposition}
	\begin{proof}
		Let $\mathcal X$ be the poset of nonempty faces of $\lk_{\Delta_a(I^{(s)})}F$. Nonzero link homology implies $F\in\Delta_a(I^{(s)})$, so $A_F\in\CC_{s-1}(P)$ by Lemma~\ref{lem:1}. The assignment
		\[
		f\colon\mathcal X\longrightarrow
		\mathcal Y=\{T\in\CC_{s-1}(P):A_F\subseteq T\},
		\qquad X\longmapsto A_{X\cup F},
		\]
		is order preserving, and $A_F$ is the least element of $\mathcal Y$. For any $T\in\mathcal Y$, put $Q=\del_P(T)$, let $U$ be the set of labels of $Q$, and put $k=s-1-|T|$. The lower fiber and the strict upper interval are
		\[
		\begin{array}{rcl}
			f^{-1}(\mathcal Y_{\le T})&
			\cong&\text{nonempty face poset of }\lk_{\Delta_{\del_G(N_G(U))}}F,\\
			\mathcal Y_{>T}&
			\cong&\text{nonempty face poset of }\CC_k(Q).
		\end{array}
		\]
		For the first, $A_{X\cup F}\subseteq T$ holds if and only if $(X\cup F)\cap N_G(U)=\varnothing$. If in addition $X\cup F$ is independent, it is in $\Delta_a(I^{(s)})$ because $A_{X\cup F}\subseteq T\in\CC_{s-1}(P)$. For the second, a set in $\mathcal Y_{>T}$ has the form $T\sqcup B$ with $\varnothing\ne B\subseteq V(Q)$. Extending $T\sqcup B$ to a cover of $P$ of size at most $s-1$ is equivalent to extending $B$ to a cover of $Q$ of size at most $k$. Both complexes contain the empty face. Indeed, $F$ is independent and $A_F\subseteq T$, while a cover of $P$ of size at most $s-1$ containing $T$ restricts to a cover of $Q$ of size at most $k$. Thus the order complexes are the barycentric subdivisions, with the convention that the empty face poset has order complex $\{\varnothing\}$. Apply Lemma~\ref{lem:2} to obtain the two homology groups, with $\del_G(N_G(U))$ in the first group.
		
		Let $U_0$ be the set of isolated vertices of $G[U]$. We have
		\[
		\del_G(N_G(U))=(\dis_G(U))\sqcup G[U_0],\qquad F\cap U=\varnothing.
		\]
		If $U_0\ne\varnothing$, its vertices are cone vertices in the first link. The nonvanishing therefore gives $U_0=\varnothing$ and $\del_G(N_G(U))=\dis_G(U)$.
		
		The graph $Q$ is a positive parallelization of $G[U]$, so it also has no isolated vertices. Its components correspond to those of $G[U]$, since copies of a vertex of $G[U]$ are connected through a copy of any neighbor. For a feasible terminal set $W$ in $G[U]$, choose one copy of each vertex in $W$. This gives a feasible terminal set $\widetilde W$ in $Q$, as feasibility is equivalent to even cardinality in each component. Project a minimum $\widetilde W$-join to the labels, retaining exactly the edges used an odd number of times. The parity at each label is the sum of the parities at its copies, so the result is a $W$-join of size at most $\mu(Q)$. Taking the maximum over $W$ gives $\mu(G[U])\le\mu(Q)$.
	\end{proof}
	
	\begin{theorem}\label{thm:6}
		Let $s\ge1$. For a graph $Q$, write $\tau(Q)$ for the minimum vertex cover size and $\gamma(Q)=\sum_D(\chi(D)-1)$, where the sum runs over the connected components $D$ of $Q$. Then
		\[
		\begin{aligned}
			&\min_{\substack{U\in\UU_s(G)\\ \tau(G[U])\le s-1}}
			\bigl\{\gamma(G[U])+\depth\kk[\Delta_{\dis_G(U)}]\bigr\}
			\le \depth S/I^{(s)}\\
			&\hspace{2em}\le \min_{\substack{U\in\UU_s(G)\\G[U]\ \mathrm{bipartite}}}
			\bigl\{c(G[U])+\depth\kk[\Delta_{\dis_G(U)}]\bigr\}.
		\end{aligned}
		\]
		In particular, $\depth S/I^{(s)}\ge c(G)$.
	\end{theorem}
	
	The component bound also follows from the depth inequality for symbolic powers of sums due to Hà, Nguyen, N.~V.~Trung, and T.~N.~Trung~\cite[Theorem~4.6]{HNTT}. See also Seyed Fakhari~\cite{SF24}. We derive it here from the same minimum that gives the comparison.
	\begin{proof}
		Choose a multidegree $z$ attaining depth. Write $a=z^+$ and $F=\{v:z_v<0\}$, and put $h=\depth S/I^{(s)}-|F|-1$. Applying \eqref{eq:2} and Proposition~\ref{prop:2} gives $Q,U,k,p$. The graph $Q$ has no isolated vertices, and $\CC_k(Q)$ is nonvoid, so $\tau(Q)\le k$. By \cref{thm:5},
		\[
		\mu(G[U])\le\mu(Q)\le k\le s-1,\qquad
		\tau(G[U])\le\tau(Q)\le k,\qquad
		p\ge\gamma(Q)=\gamma(G[U]).
		\]
		Here the labels of a cover of $Q$ cover $G[U]$. Colorings of corresponding components extend from the labels to their copies and restrict to one copy per label, so their chromatic numbers agree. Thus $U$ is admissible in the lower minimum. The nonzero link homology and \eqref{eq:3} give
		\[
		\depth S/I^{(s)}
		=p+|F|+(h-p)+1
		\ge \gamma(G[U])+\depth\kk[\Delta_{\dis_G(U)}].
		\]
		
		For the upper bound take $U\in\UU_s(G)$ with $G[U]$ bipartite. By Proposition~\ref{prop:1}, there is a multidegree $z$ with $\operatorname{supp}(z^+)=U$ and $H^j_{\mm}(S/I^s)_z\ne0$ for $j=c(G[U])+\depth\kk[\Delta_{\dis_G(U)}]$. In this degree $G^{z^+}$ is bipartite, so Lemma~\ref{lem:1} and \eqref{eq:2} give
		\[
		H^j_{\mm}(S/I^s)_z\ne0
		\ \Longrightarrow\ H^j_{\mm}(S/I^{(s)})_z\ne0.
		\]
		This proves the upper bound. For the component lower bound, write $U_C=U\cap V(C)$ in each component $C$ of $G$. The summand for $C$ in the lower minimum is
		\[
		\gamma(C[U_C])+\depth\kk[\Delta_{\dis_C(U_C)}]\ge1.
		\]
		If $U_C$ is empty, the depth term is at least one. If $U_C$ is nonempty, then $\gamma(C[U_C])\ge1$ because $G[U]$ has no isolated vertices. Summing gives $\depth S/I^{(s)}\ge c(G)$.
	\end{proof}
	
	\begin{proof}[Proof of \cref{thm:1}]
		Let $U$ attain the lower minimum in \cref{thm:6}. By \eqref{eq:1} and the inequality $b(G[U])\le\gamma(G[U])$,
		\[
		\depth S/I^s\le b(G[U])+\depth\kk[\Delta_{\dis_G(U)}]
		\le\gamma(G[U])+\depth\kk[\Delta_{\dis_G(U)}]\le \depth S/I^{(s)}.
		\]
		The upper bound in \cref{thm:6} applied to $U=\varnothing$ gives $\depth S/I^{(s)}\le\depth S/I$. If $\depth S/I^s=\depth S/I^{(s)}$, both intermediate bounds are equalities. Thus $U$ minimizes \eqref{eq:1} and $\gamma(G[U])=b(G[U])$. Since $G[U]$ has no isolated vertices, this last equality forces $G[U]$ to be bipartite. Conversely, if a bipartite $U$ minimizes \eqref{eq:1}, the upper bound in \cref{thm:6} gives $\depth S/I^{(s)}\le b(G[U])+\depth\kk[\Delta_{\dis_G(U)}]=\depth S/I^s$.
	\end{proof}
	
	\begin{corollary}\label{cor:1}
		For $s\ge1$, let $B_s$ be the minimum in \eqref{eq:1} over the sets $U$ for which $G[U]$ is bipartite. Then $d_s(G)=1$ if and only if $B_s=\depth S/I^s+1$.
	\end{corollary}
	\begin{proof}
		If $d_s(G)\le1$, choose $U$ attaining the lower bound in \cref{thm:6}. A nonbipartite component of $G[U]$ would give $\gamma(G[U])-b(G[U])\ge2$, so the lower bound would give $\depth S/I^{(s)}\ge \depth S/I^s+2$. Thus $U$ is bipartite and $B_s\le c(G[U])+\depth\kk[\Delta_{\dis_G(U)}]\le \depth S/I^{(s)}$. The upper bound in \cref{thm:6} now gives $B_s=\depth S/I^{(s)}$. Conversely, if $B_s=\depth S/I^s+1$, then \cref{thm:1} gives $\depth S/I^{(s)}>\depth S/I^s$ and \cref{thm:6} gives $\depth S/I^{(s)}\le B_s$.
	\end{proof}
	
	\section{A sharp bound on the depth difference}\label{sec:4}
	
	A minimizing support for the ordinary depth can have nonbipartite components. We replace each such component by a smaller dominating set and estimate the resulting increase in symbolic depth. The following lemma permits several replacements at once.
	
	\begin{lemma}\label{lem:8}
		Let $s\ge1$ and let $W,B_1,\ldots,B_q$ be pairwise disjoint subsets of $V$, with no edges between distinct sets. Suppose $G[W]$ is bipartite without isolated vertices (possibly empty), each $G[B_i]$ contains an edge, and
		\[
		\mu(G[W])+\sum_{i=1}^q(|B_i|-1)\le s-1.
		\]
		For $T=W\cup B_1\cup\cdots\cup B_q$, one has
		\[
		\depth S/I^{(s)}\le b(G[W])+\sum_{i=1}^q(|B_i|-1)+\depth\kk[\Delta_{\dis_G(T)}].
		\]
	\end{lemma}
	\begin{proof}
		Write $d=\depth S/I^{(s)}$ and $k_0=\mu(G[W])$. For every component $D$ of $G[W]$, Lemma~\ref{lem:3} gives a positive matching covered parallelization with matching number $\mu(D)$. Use its multiplicities as the weights on $D$. A minimum cover of the parallelization contains exactly one endpoint of every edge. Indeed, each edge belongs to a perfect matching and the minimum cover has the size of that matching. Connectedness then implies that the only minimum covers are its two color classes. Thus the minimum cover weight on $D$ is $\mu(D)$, attained exactly by its color classes. When $W\ne\varnothing$, the same construction allows any total minimum cover weight at least $k_0$ by increasing the matching number on one component.
		
		For nonempty $A_i\subseteq B_i$, let $\Gamma(A_1,\ldots,A_q)$ be generated by the maximal independent sets of $G$ that meet every $A_i$ and contain an entire color class of each component of $G[W]$. We first prove that
		\[
		k_0+\sum_i(|A_i|-1)\le s-1
		\quad\Longrightarrow\quad
		\depth\kk[\Gamma(A_1,\ldots,A_q)]\ge d.
		\]
		Any nonvoid degree complex $\Lambda=\Delta_a(I^{(s)})$ has depth at least $d$. In fact, a link witnessing $\depth\kk[\Lambda]$ at a face $F$ is unchanged when the coordinates of $a$ on $F$ are set to zero. The symbolic facet description shows that the weight test for facets containing $F$ is unchanged. Takayama's formula, with negative support $F$, then gives the inequality.
		
		We use two consequences of the depth lemma for the exact sequence
		\[
		0\longrightarrow\kk[K\cup L]\longrightarrow\kk[K]\oplus\kk[L]
		\longrightarrow\kk[K\cap L]\longrightarrow0.
		\]
		If the intersections of all nonempty subfamilies have depth at least $d$, the union has depth at least $d$. Add the complexes one at a time. The intersection with the preceding union is a union of fewer intersections, so the assertion follows by induction. If all nonempty subunions of $K_1,\ldots,K_h$ have depth at least $d$, the intersection has depth at least $d-h+1$. For this induction, put $K=\bigcap_{i<h}K_i$. Since $K\cup K_h=\bigcap_{i<h}(K_i\cup K_h)$, induction bounds the depths of $K$ and $K\cup K_h$ below by $d-h+2$. The depth lemma then bounds $\depth\kk[K\cap K_h]$ below by $d-h+1$.
		
		We now induct on $\sum_i(|A_i|-1)$. If all $A_i=\{u_i\}$, give each $u_i$ weight $s$. When $W\ne\varnothing$, choose the weights on $W$ with total minimum cover weight $s-1$. All other weights are zero. A selected facet must contain every $u_i$ and, on $W$, attain minimum complementary weight. These conditions select exactly the generators of $\Gamma(A_1,\ldots,A_q)$. The construction includes $q=0$ and $W=\varnothing$.
		
		For the induction step choose $u_i\in A_i$, set $A_i'=A_i\setminus\{u_i\}$, and choose $v_0\in\bigcup_i A_i'$. Let $e=s-1-k_0-\sum_i(|A_i|-1)$. On $\bigcup_i A_i$ give every vertex weight one, and add $e$ to the weight of $v_0$. Use the weights of total minimum cover weight $k_0$ on $W$ and give all other vertices weight zero. Put $\Lambda=\Delta_a(I^{(s)})$ and $\Gamma=\Gamma(A_1,\ldots,A_q)$. Every generator of $\Gamma$ has complementary weight at most $k_0+\sum_i(|A_i|-1)+e=s-1$, so $\Gamma\subseteq\Lambda$. If a facet $M$ of $\Lambda$ avoids all $A_i'$, its complementary weight satisfies
		\[
		a(V\setminus M)\ge k_0+e+\sum_i |A_i|-|\{i:u_i\in M\}|.
		\]
		The selection bound $s-1$ forces $u_i\in M$ for all $i$ and forces minimum complementary weight on $W$. Thus $M$ is a generator of $\Gamma$.
		
		For each $i$ with $A_i'\ne\varnothing$, put $\Omega_i=\bigcup_{v\in A_i'}\operatorname{st}_{\Lambda}(v)$, where $\operatorname{st}_K(v)=\{F:F\cup\{v\}\in K\}$. The preceding argument gives $\Lambda=\Gamma\cup\bigcup_i\Omega_i$. For any nonempty set $J$ of the available indices,
		\[
		\Gamma\cap\bigcap_{i\in J}\Omega_i=\Gamma(A_1^J,\ldots,A_q^J),
		\qquad
		A_i^J=\begin{cases}A_i',&i\in J,\\A_i,&i\notin J.\end{cases}
		\]
		A facet selected on the right certifies membership on the left. For the converse, let $F$ be a face on the left. For $i\in J$ choose $v_i\in A_i'$ with $F\cup\{v_i\}$ independent. From a generator of $\Gamma$ containing $F$, keep its chosen color classes in $W$ and a vertex in each $A_i$ with $i\notin J$. Add these vertices and the $v_i$ to $F$. The resulting set is independent because there are no edges between distinct supports. Extending it to a maximal independent set proves the equality. The induction hypothesis and the assertion about unions now give $\depth\kk[\Gamma\cap\bigcup_i\Omega_i]\ge d$. Since $\depth\kk[\Lambda]\ge d$, the exact sequence gives $\depth\kk[\Gamma]\ge d$.
		
		Assume next that none of the $G[B_i]$ has isolated vertices. Let $K_{i,v}$ be generated by the maximal independent sets containing $v$ and a color class of every component of $G[W]$. For all choices of the nonempty $A_i$,
		\[
		\Gamma(A_1,\ldots,A_q)=\bigcap_i\bigcup_{v\in A_i}K_{i,v}.
		\]
		If a face belongs to the right side, choose a compatible vertex in each $A_i$ and retain the color classes from any one of the certifying maximal independent sets. There are no edges between distinct supports, so the union of these vertices, the retained classes, and the face extends to a generator on the left. Apply the assertion about intersections successively for $i=1,\ldots,q$. At each step, distributivity expresses every subunion over the next index as a choice of $A_i$, with the previous intersections retained. The lower bound drops by at most $|B_i|-1$ at that step. Hence the complex $L=\bigcap_i\bigcap_{v\in B_i}K_{i,v}$ satisfies
		\[
		\depth\kk[L]\ge d-\sum_i(|B_i|-1).
		\]
		With no $B_i$, interpret $L$ as the complex selected by the color classes on $W$.
		
		Put $H=\dis_G(\bigcup_i B_i)$. A face of $L$ is independent, can be enlarged by one color class in each component of $G[W]$, and is compatible with every vertex in $\bigcup_i B_i$. Since each vertex of $B_i$ has a neighbor in $B_i$, compatibility forces the face to lie in $H$. Conversely, a face of $H$ compatible with the color classes can be enlarged by those classes and by each single $v\in\bigcup_iB_i$. This gives its membership in every $K_{i,v}$. Thus $L$ consists of the independent sets of $H$ that can be enlarged by a whole color class of each component of $G[W]$.
		
		Let $R=\dis_G(T)$. In each component of $G[W]$, choose one edge, and let $\Sigma$ be the join of the two point complexes on the endpoints of these edges. Choose a face $F$ of $\Delta_R$ with $\HH_h(\lk_{\Delta_R}F)\ne0$ and $|F|+h+1=\depth\kk[\Delta_R]$. The complex $\Sigma*\lk_{\Delta_R}F$ is a simplicial retract of $\lk_LF$. To see this, fix the vertices of $R$, map a vertex of $W$ to the chosen endpoint of its color, and map each remaining vertex to the chosen endpoint opposite the color of a fixed neighbor in $W$. Such a neighbor exists because $R=\dis_H(W)$. A facet certifying membership of a face in $\lk_LF$ must contain the color class dictated by each fixed neighbor. Thus the images remain compatible in every component and lie in $\Sigma*\lk_{\Delta_R}F$. The retraction fixes this subcomplex. The join formula now gives
		\[
		\HH_{h+b(G[W])}(\lk_L F)\ne0,\qquad
		\depth\kk[L]\le \depth\kk[\Delta_R]+b(G[W]).
		\]
		This proves the desired bound when the $G[B_i]$ have no isolated vertices.
		
		In general let $Z$ consist of all isolated vertices of the $G[B_i]$, and put $H'=\dis_G(Z)$. The set $Z$ is independent and has no neighbors in $W$ or in $\bigcup_i(B_i\setminus Z)$. The degree complex link at negative support $Z$ is the corresponding symbolic degree complex on $H'$ when all nonnegative weights are supported in $H'$. This gives $d\le |Z|+\depth S_{H'}/I(H')^{(s)}$. Apply the case just proved to $H'$ with $B_i\setminus Z$ in place of $B_i$. Each set retains an edge, the final residual graph is $R$, and $\sum_i(|B_i\setminus Z|-1)=\sum_i(|B_i|-1)-|Z|$. This proves the bound.
	\end{proof}
	
	\begin{lemma}\label{lem:9}
		Let $Q$ be a connected nonbipartite graph on $m$ vertices, and put $k=\mu(Q)$. For every $v\in V(Q)$ there are dominating sets $B_1,B_2$ of $Q$ with $B_1\cup B_2=V(Q)$, $B_1\cap B_2=\{v\}$, $|B_i|\le k+1$, and $E(Q[B_i])\ne\varnothing$ for $i=1,2$.
	\end{lemma}
	\begin{proof}
		By Lemma~\ref{lem:3}, take a positive factor-critical parallelization on $2k+1$ vertices. Delete one copy of $v$, choose a perfect matching of the remaining vertices, and project it to a multigraph $M$ on $V(Q)$ with $k$ edges, retaining multiplicities. Every vertex except possibly $v$ has positive degree in $M$. We construct a partition $C_1,C_2$ such that every nonisolated vertex has a neighbor in the opposite part and both $C_i\cup\{v\}$ contain an edge of $Q$.
		
		If $M$ is bipartite, use any proper two-coloring. Each color has exactly $k$ matched copies, so adjoining $v$ gives at least $k+1$ copies in the factor-critical parallelization. An independent set in that parallelization has at most $k$ vertices. Hence both enlarged parts contain an edge of $Q$. If $M$ has a nonbipartite component $D$, color an odd cycle alternately except for one monochromatic edge, then extend along trees attached to the cycle. Every vertex has a neighbor of the other color. Relative to any prescribed vertex of $D$, the monochromatic edge can be placed in either color: use a shortest path to the cycle, color it alternately, and choose the monochromatic edge incident to or avoiding the attachment vertex with the desired color. If $v\in D$, arrange a monochromatic edge in the color of $v$. The other enlarged color contains $v$ and a neighbor of the other color. If $v\notin D$, choose a neighbor $u$ of $v$ in $Q$ and arrange a monochromatic edge in $D$ opposite the color of $u$. One enlarged color contains $uv$ and the other contains the monochromatic edge. Color the other nontrivial components along spanning trees, reversing colors where necessary. A possible isolated vertex $v$ may have either color. Now put $B_i=C_i\cup\{v\}$. Both dominate $Q$, because all vertices other than $v$ have crossing neighbors. Each color has at most $k$ nonisolated vertices, as distinct vertices of one color have distinct incident crossing edges. Thus $|B_i|\le k+1$, as desired.
	\end{proof}
	
	\begin{proof}[Proof of \cref{thm:2}]
		Each bipartite component of $G$ contributes at least one to the minimum in \eqref{eq:1}. The link at a smallest maximal independent set in \eqref{eq:3} gives $\depth S/I\le i(G)$. Consequently
		\[
		b(G)\le\depth S/I^s\le\depth S/I^{(s)}
		\le\depth S/I\le i(G).
		\]
		
		Fix $U$ minimizing \eqref{eq:1}. Let $W$ be the union of the vertex sets of the bipartite components of $G[U]$, and let $Q_1,\ldots,Q_q$ be the nonbipartite components. Put $m_j=|V(Q_j)|$. Assign each vertex of $N_G[U]\setminus U$ having no neighbor in $W$ to one $Q_j$ in which it has a neighbor, and let $W_j$ be the set assigned to $Q_j$.
		
		In each $Q_j$, choose a vertex $v$ uniformly and then either of the two sets in Lemma~\ref{lem:9} with probability $1/2$. Denote the resulting set by $B_j$. Since their intersection is $\{v\}$ and their union is $V(Q_j)$, for each $u\in V(Q_j)$ we have
		\[
		\mathbb P(u\in B_j)=\frac1{m_j}+\frac12\left(1-\frac1{m_j}\right)
		=\frac{m_j+1}{2m_j},\qquad
		\mathbb E(|B_j|-1)=\frac{m_j-1}{2}.
		\]
		Put $T=W\cup\bigcup_jB_j$. The sets satisfy the inequality in Lemma~\ref{lem:8}, since $|B_j|-1\le\mu(Q_j)$ and $\mu$ adds over components. The ordinary minimizing formula and that lemma give
		\[
		d_s(G)\le\sum_j(|B_j|-1)+
		\depth\kk[\Delta_{\dis_G(T)}]-\depth\kk[\Delta_{\dis_G(U)}].
		\]
		Let $H=\dis_G(T)$ and $H'=\dis_G(U)$. Since $T$ dominates $G[U]$, $H'$ is an induced subgraph of $H$. Hochster's formula gives $\operatorname{pd}\kk[\Delta_H]\ge \operatorname{pd}\kk[\Delta_{H'}]$ over the respective polynomial rings, and Auslander--Buchsbaum then bounds the last depth difference by $|V(H)\setminus V(H')|$. Every vertex in this difference lies in some $W_j$. For $y\in W_j$, choose a neighbor $u\in V(Q_j)$. Then
		\[
		\mathbb P(y\in V(H)\setminus V(H'))\le \mathbb P(u\notin B_j)
		=\frac{m_j-1}{2m_j}.
		\]
		Taking expectations gives
		\[
		d_s(G)\le\sum_{j=1}^q\frac{m_j-1}{2m_j}(m_j+|W_j|)
		\le \frac{s-1}{2s-1}n.
		\]
		For the last inequality, Lemma~\ref{lem:3} gives $m_j\le 2\mu(Q_j)+1\le2s-1$, and the sets $V(Q_j)$ and $W_j$ are pairwise disjoint. The integer bound follows, and Example~\ref{ex:1} attains it on connected graphs at each fixed $s\ge2$.
	\end{proof}
	
	\begin{figure}[h]
		\centering
		\begin{tikzpicture}[
			core edge/.style={black, line width=.56pt},
			leaf edge/.style={black!75, line width=.48pt},
			core vertex/.style={circle, fill=black, inner sep=1.8pt},
			leaf vertex/.style={circle, draw=black, fill=white, inner sep=1.55pt},
			vertex label/.style={font=\small, inner sep=1pt}]
			\def\coreorder{5}
			\foreach \i in {1,...,\coreorder} {
				\pgfmathsetmacro{\angle}{90-360*(\i-1)/\coreorder}
				\coordinate (core-\i) at (\angle:1.42);
				\coordinate (text-\i) at (\angle:1.75);
				\coordinate (leaf-\i-1) at ({\angle-13}:2.25);
				\coordinate (leaf-\i-2) at ({\angle+13}:2.25);
			}
			\foreach \i in {1,...,\coreorder} {
				\foreach \j in {1,...,\coreorder} {
					\ifnum\i<\j\relax
					\draw[core edge] (core-\i)--(core-\j);
					\fi
				}
				\foreach \j in {1,2} {
					\draw[leaf edge] (core-\i)--(leaf-\i-\j);
					\node[leaf vertex] at (leaf-\i-\j) {};
				}
			}
			\foreach \i in {1,...,\coreorder} {
				\node[core vertex] at (core-\i) {};
				\node[vertex label] at (text-\i) {$v_{\i}$};
			}
		\end{tikzpicture}
		\caption{$K_5$ with pendant leaves.}
		\label{fig:1}
	\end{figure}
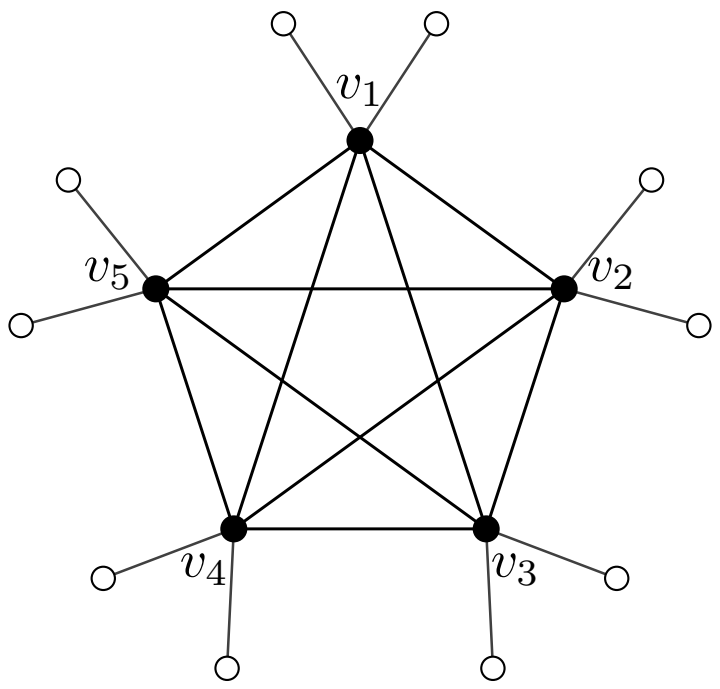
	
	\Needspace{8\baselineskip}
	\begin{example}\label{ex:1}
		Obtain $W$ from $K_m$ with $m\ge2$ by attaching $p_i$ leaves to the core vertex $v_i$, where $1\le p_1\le\cdots\le p_m$. Let $P_j=\sum_{i=1}^j p_i$, with $P_0=0$. Then
		\[
		\depth\kk[\Delta_W]=1+P_{m-1},\qquad
		\depth S_W/I(W)^{(t)}=k-1+P_{m-k}\quad(t\ge2,\ k=\min\{t,m\}).
		\]
		For $m=2s-1$, $s\ge2$, and $p_i=p$ for every $i$, we have
		\[
		\depth S_W/I(W)^s=0,\qquad
		\depth S_W/I(W)^{(s)}=(s-1)(p+1)=\frac{(s-1)|V(W)|}{2s-1}.
		\]
	\end{example}
	\begin{proof}
		\Cref{fig:1} shows $m=5$ and $p_i=2$ for every $i$. For the initial depth, induct on $m$, with depth one when $m=1$. By induction, $\del_W(v_m)$ has depth $1+P_{m-2}+p_m$, and $\dis_W(v_m)$ consists of $P_{m-1}$ isolated vertices. The vertex deletion inequality gives depth at least $1+P_{m-1}$. The maximal independent set consisting of $v_m$ and the leaves at the other core vertices gives the reverse bound by~\cref{eq:3}.
		
		For $t\ge2$, take a nonempty set $U$ in the lower minimum of \cref{thm:6} and let $h$ be the number of its core vertices. The core clique gives $1\le h\le k$, since $h-1\le\tau(W[U])\le t-1$. The graph $\dis_W(U)$ consists of the leaves at the omitted core vertices, so
		\[
		\gamma(W[U])+\depth\kk[\Delta_{\dis_W(U)}]\ge h-1+P_{m-h}\ge k-1+P_{m-k}.
		\]
		The last inequality uses $p_i\ge1$. The empty set contributes $1+P_{m-1}$, also at least $k-1+P_{m-k}$. For the upper bound in Lemma~\ref{lem:8}, take $B_1=\{v_{m-k+1},\ldots,v_m\}$ and an empty bipartite set. Its cost is $k-1\le t-1$, and its residual graph consists of $P_{m-k}$ isolated vertices.
		
		In a clique a minimum join pairs the terminals, so $\mu(K_{2s-1})=s-1$. The full core is dominating and nonbipartite. It gives ordinary depth zero by~\cref{eq:1}, and the symbolic formula gives the other equality.
		
		At $s=2$, the bound $\lfloor n/3\rfloor$ is attained by a connected graph for every $n\ge1$. For $n\ge6$, distribute $n-3$ leaves as evenly as possible among the three vertices of a triangle, so $p_1=\lfloor(n-3)/3\rfloor$. The core triangle gives ordinary depth zero, and the symbolic formula gives depth $1+p_1=\lfloor n/3\rfloor$. For $3\le n\le5$, attach the $n-3$ leaves to one triangle vertex. The triangle still gives ordinary depth zero, and the universal vertex gives symbolic depth one by \cref{thm:4}. For $n=1,2$, the connected graphs are bipartite and the bound is zero.
	\end{proof}
	
	\section{Equality at large exponents}\label{sec:5}
	
	Equality $\depth S/I^{(s)}=\depth S/I$ is tested using a dominating induced bipartite subgraph with few components. The ordinary stability bound then yields the tests for the other two equalities.
	
	\begin{lemma}\label{lem:10}
		Let $d\ge2$ and let $v$ be a vertex of $G$. Suppose that
		\[
		\HH_{d-1-|T|}(\Delta_{\dis_G(\{v\}\cup T)})=0
		\]
		for every independent $T\subseteq N_G(v)$ with $2\le |T|\le d$. If a $(d-1)$-cycle $z$ in $\Delta_G$ has nonzero class, there is a neighbor $u$ of $v$ in the support of $z$ and a $(d-2)$-cycle $a$ in $\Delta_{\dis_G(\{u,v\})}$ for which $([u]-[v])*a$ has nonzero class in $\Delta_G$. Here $*$ denotes the oriented join of chains.
	\end{lemma}
	\begin{proof}
		Let $K=\operatorname{st}_{\Delta_G}(v)$ be the closed star of $v$. As $K$ is a cone, the map $\HH_{d-1}(\Delta_G)\to H_{d-1}(\Delta_G,K;\kk)$ is an isomorphism. A relative face has a nonempty intersection $T$ with $N_G(v)$. Order the vertices of $T$ first. The remaining vertices lie in $\dis_G(\{v\}\cup T)$, so the image of $z$ has the unique expression
		\[
		\sum_T[T]*a_T,\qquad
		a_T\in\widetilde C_{d-1-|T|}(\Delta_{\dis_G(\{v\}\cup T)};\kk).
		\]
		Let $p$ be the largest $|T|$ with $a_T\ne0$. The boundary terms at level $p$ come only from the boundaries of the $a_T$, so $\partial a_T=0$ for those $T$. If $p\ge2$, the hypothesis gives $a_T=\partial b_T$. Subtract the boundary of $(-1)^p[T]*b_T$. The term $[T]*a_T$ cancels, and each new term is indexed by a proper subset of $T$. Iterating gives a homologous relative cycle $\sum_u[u]*a_u$ with $\partial a_u=0$. Since each $b_T$ is supported outside $N_G[v]$, the new indices arise only by deleting vertices of $T$. Thus each $u$ belongs to the support of $z$. Each cycle $([u]-[v])*a_u$ lifts $[u]*a_u$ to an absolute cycle, since $[v]*a_u$ lies in the star of $v$. Their sum represents the original nonzero class, so at least one summand has nonzero class.
	\end{proof}
	
	\begin{lemma}\label{lem:11}
		A set $B\subseteq V$ dominates $G$ if $N_G[B]=V$. Every $G$ has such a set $B$ for which $G[B]$ is bipartite and $c(G[B])\le\depth S/I$. If $\depth S/I>c(G)$, $B$ can be chosen so that this inequality is strict. In particular, if $C$ is connected, $\depth\kk[\Delta_C]>1$ and $m=|V(C)|$, there is an induced bipartite support $U$ without isolated vertices satisfying
		\[
		\mu(C[U])\le m-3,\qquad c(C[U])+\depth\kk[\Delta_{\dis_C(U)}]\le\depth\kk[\Delta_C]-1.
		\]
	\end{lemma}
	\begin{proof}
		We prove the assertion about domination by induction on the order of $G$. If $\depth S/I=c(G)$, each component is a singleton or a nontrivial join by \eqref{eq:3}. A singleton or an edge across a join partition in each component gives the assertion. For disconnected $G$, apply induction to its components and take the union. We may therefore assume $G$ is connected and $d=\depth S/I\ge2$. Suppose no dominating induced bipartite graph has at most $d-1$ components. For any nonempty set $B$ inducing a bipartite graph, apply induction to $H=\dis_G(B)$. If $B'$ is the resulting bipartite dominating set of $H$, then there are no edges between $B$ and $B'$ and $N_G[B\cup B']=V$. Thus $c(G[B\cup B'])=c(G[B])+c(H[B'])$, giving
		\[
		c(G[B])+\depth\kk[\Delta_{\dis_G(B)}]\ge d.
		\]
		If $B$ is a singleton or an edge and $\depth\kk[\Delta_{\dis_G(B)}]=d-1$, the strict part of induction implies that $\dis_G(B)$ has exactly $d-1$ components, each a singleton or a nontrivial join.
		
		\smallskip\noindent\textit{Neighbors of a singleton or edge.} Suppose $B$ consists of a singleton or an edge and $\depth\kk[\Delta_{\dis_G(B)}]=d-1$. We claim that
		\[
		|N_G(y)\cap B|=1\quad\Longrightarrow\quad
		N_G(y)\cap V(\dis_G(B))=\varnothing
		\qquad(y\notin B).
		\]
		If $y$ violates this condition, $G[B\cup\{y\}]$ is a tree. Write $H=\dis_G(B)$. Each component $D$ of $H$ is a singleton or a join of two nonempty induced subgraphs. Fix one such partition for every nonsingleton component. After adding $y$, the residual on $D$ is $\del_D(N_G(y)\cap V(D))$. If it is nonempty and lies in one part of a nonsingleton component, choose a vertex of the other part and add it to the tree. This vertex is adjacent to $y$ and to every residual vertex of $D$, and it has no neighbor in $B$. Vertices chosen from different components are nonadjacent, so the new set still induces a tree. If any component disappears, the residual has at most $d-2$ components. Each is a singleton or meets both parts of the original join and hence has depth one. This contradicts the preceding inequality.
		
		In the remaining case no component disappears and no extra vertices were needed. Choose a component $D$ containing a neighbor of $y$. It has both a neighbor and a nonneighbor of $y$ and is nonsingleton. The edges across the join partition form a connected complete bipartite graph on $V(D)$, so one such edge $xx'$ joins $N_G(y)\cap V(D)$ to its complement in $D$. Adding $x,x'$ attaches the path $y,x,x'$ to the tree on $B\cup\{y\}$ and dominates $D$. It leaves the other residual components unchanged, so the residual depth is at most $d-2$. This again contradicts the preceding inequality.
		
		\smallskip\noindent\textit{An induced matching representing homology.} Suppose the link of a nonempty face $F$ attains depth $d$. For $v\in F$, the link of $F\setminus\{v\}$ in $\Delta_{\dis_G(v)}$ equals $\lk_{\Delta_G}F$. The link formula for depth therefore gives $\depth\kk[\Delta_{\dis_G(v)}]\le d-1$, and the inequality for $B=\{v\}$ gives equality. Connectedness and $d\ge2$ then give an edge from a neighbor of $v$ to the nonempty residual, contrary to the claim. Thus $\HH_{d-1}(\Delta_G)\ne0$. For any independent $T\subseteq N_G(v)$ with $2\le |T|\le d$, the set $\{v\}\cup T$ induces a star, so the preceding inequality gives depth at least $d-1$ for its residual. By~\cref{eq:3}, the vanishing hypothesis of Lemma~\ref{lem:10} holds. That lemma yields an edge $uv$ and a cycle $a$ in $\Delta_{\dis_G(\{u,v\})}$ with $[([u]-[v])*a]\ne0$. The residual has depth $d-1$, and hence $d-1$ components, each of depth one. Its homology in degree $d-2$ is the tensor product of their zeroth reduced homology groups by the join formula. Each group is generated by differences of vertices in distinct components of the corresponding independence complex, which are edges of $G$. Consequently there exists an induced matching $M=\{e_i=\{a_i,b_i\}:1\le i\le d\}$ such that the join cycle
		\[
		Z(M)=([a_1]-[b_1])*\cdots*([a_d]-[b_d])
		\]
		has nonzero class in $\Delta_G$.
		
		\smallskip\noindent\textit{Adjacency to a homologically nonzero matching.} The endpoints of any induced matching with this property dominate $G$, since otherwise the cycle bounds a cone on an undominated vertex. For each $e_i$, the join of the other factors is nonzero in the homology of its residual, since a filling there would fill $Z(M)$. Therefore $\depth\kk[\Delta_{\dis_G(e_i)}]=d-1$ and the preceding claim applies to $e_i$. Put $J(x)=\{i:N_G(x)\cap e_i\ne\varnothing\}$ and $X_i=\{x:J(x)=\{i\}\}$. Every $J(x)$ is nonempty (including for matching endpoints). If $|J(y)|\ge2$ and $i\in J(y)$, then $y$ is adjacent to both endpoints of $e_i$: otherwise it violates the claim for $e_i$. This rule applies to every induced matching with nonzero join class.
		
		For $x\in X_i\setminus e_i$, the identity $[a_i]-[b_i]=([a_i]-[x])+([x]-[b_i])$ shows that at least one of the two replacement cycles has nonzero class. If a replacement pair is independent, the join of its $1$-simplex with the other factors fills the corresponding cycle. Thus we obtain an induced matching of the same kind by replacing one endpoint by $x$. Applying the adjacency rule to the new matching proves two facts. If $|J(y)|\ge2$ and $i\in J(y)$, then $y$ is adjacent to every vertex of $X_i$. And distinct $X_i,X_j$ are anticomplete. Indeed, in the first case $y$ is adjacent to the retained endpoint and another edge, so it must be adjacent to $x$. In the second, an edge from $x\in X_i$ to $x'\in X_j$ would give $x'$ exactly one neighbor on the new edge and a neighbor on $e_j$.
		
		Suppose $|J(y)|\ge2$. Apply Lemma~\ref{lem:10} at $y$ to $Z(M)$. Its support assertion gives a neighbor $w\in e_i$ of $y$ with $\HH_{d-2}(\Delta_{\dis_G(\{y,w\})})\ne0$. Again the residual has depth $d-1$ and exactly $d-1$ components. Write $e_i=\{w,w'\}$. Since $y$ is adjacent to $w'$ and every vertex of $X_i$, we have
		\[
		\dis_G(\{y,w\})=\dis_G(e_i\cup\{y\}).
		\]
		Indeed, any vertex surviving $N_G[\{y,w\}]$ that is adjacent to $w'$ would have neighbors on only $e_i$ by the adjacency rule. Such a vertex belongs to $X_i$ and is therefore adjacent to $y$, a contradiction. The set $N_G(y)\cap V(\dis_G(e_i))$ is nonempty because $y$ is adjacent to an endpoint of another matching edge. Each vertex in this set has exactly one neighbor in $\{y,w\}$, namely $y$, because it lies outside $N_G[e_i]$. The claim for $\{y,w\}$ therefore excludes every edge from this set to the surviving residual. Thus it is a union of components of $\dis_G(e_i)$. Removing it leaves at most $d-2$ components, a contradiction. Therefore all vertices lie in the pairwise anticomplete sets $X_1,\ldots,X_d$, contradicting connectedness. This proves the assertion about dominating sets.
		
		\smallskip\noindent\textit{The size of the support.} Choose a dominating induced bipartite set $B$ in $C$ with at most $\depth\kk[\Delta_C]-1$ components, minimizing its cardinality among such sets. If $B$ were independent, it would be maximal independent by domination, and the link at $B$ would give $|B|\ge\depth\kk[\Delta_C]$. Choose a spanning tree in a nontrivial component of $C[B]$. Each of two distinct leaves of the tree has a private neighbor outside $B$: deleting that leaf preserves the component count and bipartiteness, so it must destroy domination. The private neighbors are distinct. Hence $|B|\le m-2$ and $|B|-c(C[B])\le m-3$. Let $Z$ be the isolated vertices of $C[B]$ and $U=B\setminus Z$. Then $Z$ is an independent dominating set of $\dis_C(U)$, so it is maximal independent there and $\depth\kk[\Delta_{\dis_C(U)}]\le |Z|$ by~\cref{eq:3}. Using spanning trees to bound $\mu(C[U])\le |U|-c(C[U])=|B|-c(C[B])$ proves both assertions.
	\end{proof}
	
	For any connected graph $H$, $\mu(H)\le |V(H)|-1$ by taking joins in a spanning tree. If $H$ contains an odd cycle of length $2h+1$, extend the cycle to a spanning connected unicyclic subgraph. Taking the symmetric difference of a join with the cycle when necessary gives
	\[
	\mu(H)\le |V(H)|-h-1.
	\]
	The bound also applies to induced subgraphs with a specified spanning unicyclic subgraph.
	
	\begin{proposition}\label{prop:3}
		For every $s\ge\max\{2,n-c(G)-1\}$, one has $\depth S/I^s=b(G)$. The bound for testing bipartiteness in \cref{thm:3} is sharp whenever $n-c(G)\ge2$.
	\end{proposition}
	\begin{proof}
		For a singleton or complete bipartite component $C$, take $U_C=\varnothing$. For $C=K_3$, take $U_C=V(C)$, of join number one. A bipartite component of order $m\ge4$ not complete bipartite has a connected dominating induced support obtained by deleting two leaves of a spanning tree. Its join number is at most $m-3$. For a nonbipartite component of order $m\ge4$, extend an odd cycle to a spanning unicyclic subgraph. If the cycle is not spanning, remove a leaf outside it. Otherwise retain the whole cycle (of length at least five). The resulting connected dominating nonbipartite support has cost at most $m-3$ by the bound for an odd cycle. All these choices give ordinary depth $b(C)$ in~\cref{eq:1}. The sum of the spanning tree bounds $|V(C)|-1$ is $n-c(G)$. A component of order at least four saves at least two, and a component of order two or three saves at least one. Thus the sum of the join numbers is at most $n-c(G)-2$ if there is a component of order at least four or at least two nonsingleton components. In the remaining cases the cost is at most one. Since ordinary depth is at least $b(G)$, the claimed threshold follows.
		
		For sharpness, fix $n$ and $c$ with $n-c\ge2$ and put $m=n-c+1$. If $m=3$, take a triangle, with equality at $s=1$. For $m\ge4$, let $H$ be a triangle with a path of $m-3$ edges attached at one vertex, and put $s=m-3$. The attachment vertex and the internal path vertices form a dominating induced path of join number $s-1$ when $m\ge5$. Hence \cref{thm:6} gives symbolic depth one. For $m=4$, the attachment vertex is universal and the symbolic depth is one by \cref{thm:1,thm:6}. A support contributing zero to \cref{eq:1} must dominate the graph and induce a nonbipartite graph in every component. It therefore contains the triangle and all internal path vertices. Take the odd-degree vertices of the edge set consisting of the $m-4$ internal bridges and one triangle edge. The terminal parity across each bridge cut forces the bridge, and the remaining two odd vertices require a triangle edge. Hence $\mu(H[U])\ge m-3$, so no such support is admissible. Both depths therefore equal one. Adding $c-1$ isolated vertices gives the prescribed $n$ and $c$ while preserving equality.
	\end{proof}
	
	\begin{proof}[Proof of \cref{thm:3}]
		Put $N=\max\{2,n-c(G)-1\}$.
		Suppose $s\ge N$ and $\depth S/I^s=\depth S/I^{(s)}$. By Proposition~\ref{prop:3} and Theorem~\ref{thm:6},
		\[
		b(G)=\depth S/I^s=\depth S/I^{(s)}\ge c(G)\ge b(G).
		\]
		Hence $c(G)=b(G)$, so $G$ is bipartite. Conversely, if $G$ is bipartite, then $I^s=I^{(s)}$ for all $s\ge1$ by~\cite{SVV}. This proves \textup{(i)}, and Proposition~\ref{prop:3} gives sharpness.
		
		Suppose $\depth S/I>c(G)$. Additivity of initial depth gives a component $C$ with $\depth\kk[\Delta_C]>1$. By Lemma~\ref{lem:11} it has an induced bipartite support $U$ without isolated vertices such that $\mu(C[U])\le |V(C)|-3\le |V|-c(G)-2$ and
		\[
		c(C[U])+\depth\kk[\Delta_{\dis_C(U)}]\le\depth\kk[\Delta_C]-1.
		\]
		For each $s\ge N$ this is an admissible support in $G$. The upper bound in \cref{thm:6} gives
		$\depth S/I^{(s)}\le c(C[U])+\depth\kk[\Delta_{\dis_C(U)}]+\sum_{D\ne C}\depth\kk[\Delta_D]\le\depth S/I-1$.
		If $\depth S/I=c(G)$, the bounds in \cref{thm:1,thm:6} give $\depth S/I^{(s)}=\depth S/I$ for all $s$. By additivity, $\depth S/I=c(G)$ precisely when $\depth S_C/I(C)=1$ for every component $C$. For a component with an edge, the depth criterion in \cref{sec:1} makes this equivalent to its complement being disconnected. This proves \textup{(ii)}.
		
		For a connected bipartite graph with an edge, each color class is a clique in the complement. The complement is disconnected exactly when it has no edge between the two classes, that is, when the original graph is complete bipartite. This proves \textup{(iii)} from \textup{(i)} and \textup{(ii)}. In each case the corresponding graph condition gives equality for every $s\ge1$. Conversely, an infinite set of positive exponents contains an exponent at least $N$.
	\end{proof}
	
	Write $\dstab(I)$ and $\sdstab(I)$ for the least exponents from which the ordinary and symbolic depths, respectively, are constant.
	
	\begin{corollary}\label{cor:2}
		Suppose symbolic depth is constant for all positive exponents. Put $c=c(G)$ and $r=c-b(G)$. Then for all $s\ge1$,
		\[
		\depth S/I^{(s)}=c,\qquad \depth S/I^s=c-\min\{s-1,r\},\qquad \dstab(I)=r+1.
		\]
		In particular, $d_s(G)=\min\{s-1,r\}$.
	\end{corollary}
	\begin{proof}
		By \cref{thm:3}, each component $C$ satisfies $\depth\kk[\Delta_C]=1$. Every nonbipartite component has at least two vertices and is a nontrivial join. At least one part of a join partition contains an edge, since otherwise the component would be bipartite. Its endpoints together with a vertex in the opposite part form a dominating triangle. Take $U$ to be the union of one such triangle in each of $k=\min\{s-1,r\}$ distinct components. Each triangle has $\mu=1$ and contributes zero to the ordinary minimum in~\cref{eq:1}. The remaining components contribute one each. Thus $\depth S/I^s\le c-k$. Conversely, a component of $G$ contributes at least one to~\cref{eq:1} unless it meets a nonbipartite component of $G[U]$. The number of components that do so is at most $r$ and at most $\mu(G[U])\le s-1$. Hence $\depth S/I^s\ge c-k$. The formula for the index follows, including $r=0$.
	\end{proof}
	
	\section{Initially Cohen--Macaulay quotients}\label{sec:6}
	
	For $P\in\Ass_S M$, the Auslander--Buchsbaum formula over $S_P$ and over $S$ gives
	\[
	\operatorname{ht}P=\operatorname{pd}_{S_P} M_P
	\le \operatorname{pd}_S M=n-\depth M.
	\]
	In particular, $\depth M\le\indim M$. The symbolic primary decomposition is irredundant. Indeed, localizing at $P_F$ removes all the other factors, since the primes $P_F$ are incomparable. Hence $\Ass_S(S/I^{(s)})=\{P_F:F\in\cF(G)\}$ and $\indim S/I^{(s)}=i(G)$ for every $s$. The minimal primes of $I^s$ are the same, so $\indim S/I^s\le i(G)$.
	
	\begin{proof}[Proof of \cref{thm:4}]
		The independent domination number adds over connected components, and $i(C)=1$ exactly when $C$ has a universal vertex. Thus \textup{(iii)} and \textup{(iv)} are equivalent. If $i=c$, then
		\[
		c\le\depth S/I^{(s)}\le\indim S/I^{(s)}=i=c
		\]
		for every $s\ge1$. This proves \textup{(i)} and the stated depth formula. The implication \textup{(i)} $\Rightarrow$ \textup{(ii)} is immediate.
		
		For the converse, choose a component $C$ with $r=i(C)\ge2$ and a maximal independent set $A$ of $G$ of size $i$. Its intersection with $V(C)$ has size $r$. We will use a set $U$ satisfying
		\[
		(A\setminus U)\cap N_G[U]=\varnothing.
		\]
		Then $A\setminus U$ is maximal independent in $\dis_G(U)$, since $A$ dominates $G$. For a bipartite $G[U]$ without isolated vertices, the link formula \eqref{eq:3} and the upper bound of \cref{thm:6} give
		\[
		\depth S/I^{(s)}\le c(G[U])+|A\setminus U|
		\qquad(s\ge\mu(G[U])+1).
		\]
		
		If $x\in V(C)\setminus A$ has $b\ge2$ neighbors in $A$, take $U=\{x\}\cup(N_G(x)\cap A)$. This is a star, so
		\[
		\mu(G[U])=b\le r,\qquad
		c(G[U])+|A\setminus U|=1+i-b<i.
		\]
		The required disjointness holds because $A$ is independent and all the neighbors of $x$ in $A$ belong to $U$.
		
		Otherwise $|N_G(x)\cap A|=1$ for every $x\in V(C)\setminus A$. Group those vertices by their unique neighbor in $A\cap V(C)$, including that neighbor in its group. There are $r\ge2$ groups, so connectedness gives an edge $xy$ joining two groups, with distinct neighbors $u$ and $v$ in $A$. Put $U=\{u,x,y,v\}$. The sequence $u,x,y,v$ is an induced path, and $(A\setminus U)\cap N_G[U]=\varnothing$. This time
		\[
		\mu(G[U])=3,\qquad c(G[U])+|A\setminus U|=1+i-2<i .
		\]
		In both cases, $\depth S/I^{(s)}<i$ for $s\ge\max\{4,r+1\}$. Since $r\le i-c+1$, condition \textup{(ii)} fails whenever \textup{(iii)} fails.
	\end{proof}
	
	\begin{lemma}\label{lem:12}
		Let $r\ge3$. Construct $T$ from the star with center $x$ and neighbors $u_1,\ldots,u_r$ by adjoining $m_j\ge r-1$ leaves to $u_j$ for $1\le j\le r$. Then $i(T)=r$, and for all $s\ge1$,
		\[
		\depth S_T/I(T)^s=\depth S_T/I(T)^{(s)}=\begin{cases}r&1\le s\le r,\\1&s\ge r+1.\end{cases}
		\]
	\end{lemma}
	\begin{proof}
		A maximal independent set meets each branch, and $A=\{u_1,\ldots,u_r\}$ is maximal independent, so $i(T)=r$. The graphs $\del_T(x)$ and $\dis_T(x)$ consist of $r$ stars and $\sum_jm_j$ isolated vertices, respectively. The vertex deletion inequality and $\depth S_T/I(T)\le i(T)$ give initial depth $r$.
		
		Since $T$ is bipartite, \cref{eq:1} computes both depths. For $s\le r$, an admissible $T[U]$ has at most $r-1$ edges because the join number of a forest equals its number of edges. If $x\notin U$ and $U$ meets $q$ branches, then $T[U]$ contributes $q$ components and the other $r-q$ stars survive in $\dis_T(U)$ when $q>0$. If $q=0$, the empty set contributes $r$. If $x\in U$, some $u_j$ is omitted, leaving its $m_j\ge r-1$ leaves isolated in $\dis_T(U)$ in addition to the component containing $x$ in $T[U]$. Thus every contribution is at least $r$. For $s\ge r+1$, the dominating star on $\{x\}\cup A$ contributes one, and \cref{thm:6} gives the lower bound.
	\end{proof}
	
	\begin{corollary}\label{cor:3}
		For every $i>c\ge1$ there is a forest $G$ with $i(G)=i$ and $c(G)=c$ such that $\depth S/I^{(s)}=i$ for $1\le s<B_0$ and $\depth S/I^{(s)}=c$ for $s\ge B_0$, where $B_0=\max\{4,i-c+2\}$. Thus the bound $B_0$ in Theorem~\ref{thm:4} is sharp as a bound depending only on $i,c$.
	\end{corollary}
	\begin{proof}
		Put $r=i-c+1$. For $r\ge3$, take the tree in Lemma~\ref{lem:12} with $m_j=r-1$. For $r=2$, take $P_6$. Its second and fifth vertices form a maximal independent set. As $P_6$ has no universal vertex and its complement is connected, $i(P_6)=\depth S_{P_6}/I(P_6)=2$. For $s\le3$, a nonempty support in \cref{eq:1} contributes at least two because it has two components or induces an edge or a three-vertex path with a nonempty residual graph. For $s\ge4$, the middle four vertices form a dominating path of join number three, which gives depth one by \cref{eq:1,thm:6}. Add $c-1$ isolated vertices in both cases to raise the depths and the initial dimension by $c-1$.
	\end{proof}
	
	\begin{proposition}\label{prop:4}
		If every symbolic quotient is initially Cohen--Macaulay, then every ordinary quotient is initially Cohen--Macaulay and
		\[
		\indim S/I^s=\depth S/I^s=c(G)-\min\{s-1,c(G)-b(G)\}\qquad(s\ge1).
		\]
	\end{proposition}
	\begin{proof}
		By Theorem~\ref{thm:4}, all components have a universal vertex, so symbolic depth is constant. Apply Corollary~\ref{cor:2} and set $c=c(G)$ and $r=c-b(G)$. Put $k=\min\{s-1,r\}$. If $k=0$, then $\depth S/I^s=c=i(G)$, so $\depth S/I^s\le\indim S/I^s\le i(G)$ gives the claim. Suppose $k>0$. Choose a dominating triangle $T_j$ in each of $k$ distinct nonbipartite components, and let $F$ consist of one universal vertex from each of the other components. We show directly that $P_F=(x_v:v\notin F)$ is associated to $S/I^s$.
		
		In the ring $S_F=S[x_v^{-1}:v\in F]$, the localized edge ideal is the sum of the edge ideals of the $k$ chosen components and the ideal of variables outside $F$ in the other components. Choose an edge $uv$ of $T_1$ and put
		\[
		M=(x_ux_v)^{s-1-k}\prod_{j=1}^k\prod_{w\in T_j}x_w.
		\]
		
		The number of edge factors of $M$ in the first component is at most $s-k$ by total degree. Each of the other $k-1$ selected components contributes at most one. These bounds are attained by taking $s-1-k$ copies of the edge $uv$ and one edge from each triangle. Thus
		\[
		M\in I^{s-1}S_F\setminus I^sS_F.
		\]
		For $y\notin F$ in a chosen component, there is a neighbor of $y$ on its dominating triangle. Pairing $y$ with that neighbor and taking the edge on the other two vertices supplies one additional factor in $x_yM$. If $y$ belongs to another component, then $x_y\in IS_F$, since its universal vertex is inverted. Consequently
		\[
		x_yM\in I^sS_F\quad(y\notin F),\qquad
		(I^sS_F:M)=P_FS_F.
		\]
		For the equality, the colon is proper and monomial, and any monomial outside $P_FS_F$ is a unit. Contraction gives $P_F\in\Ass_S(S/I^s)$ and hence
		\[
		\depth S/I^s\le\indim S/I^s\le |F|=c-k=\depth S/I^s .
		\]
	\end{proof}
	
	For $s\ge3$, Rinaldo, Terai, and Yoshida~\cite{RTY} characterized Cohen--Macaulay symbolic quotients by disjoint unions of complete graphs and Cohen--Macaulay ordinary quotients by disjoint unions of edges and isolated vertices. For Stanley--Reisner ideals in general, Minh and N.~V.~Trung~\cite{MTr} and Varbaro~\cite{Var} characterized Cohen--Macaulayness of all symbolic quotients by the matroid property.
	
	More recently, Minh and Vu~\cite{MV26} proved that $S/I^{(t)}$ (respectively, $S/I^t$) is sequentially Cohen--Macaulay for some $t\ge3$ (equivalently, for all $t\ge1$) if and only if $G$ is $(P_4,C_4,P_3\sqcup P_3)$-free (respectively, $(P_4,C_4,P_3\sqcup P_3,P_3\sqcup K_3)$-free). In either case, $G$ is $(P_4,C_4)$-free, so every connected component of $G$ has a universal vertex. Hence, by Theorem~\ref{thm:4} and Proposition~\ref{prop:4}, both ordinary and symbolic quotients are initially Cohen--Macaulay for every $s\ge1$, and
	\[
	\depth S/I^{(s)}-\depth S/I^s
	=\min\{s-1,c(G)-b(G)\}.
	\]
	In particular, under either of these conditions, $G$ is bipartite if and only if $\depth S/I^s=\depth S/I^{(s)}$ for some $s\ge2$. Neither converse holds for $s\ge3$, as shown by $G=P_3\sqcup P_3$, since each of its connected components has a universal vertex, but $G$ is not $(P_3\sqcup P_3)$-free.
	
	\section{The eventual depth difference}\label{sec:7}
	
	Let $L(G)=\lim_{s\to\infty}\depth S/I^{(s)}$ and $d_\infty(G)=\lim_{s\to\infty}d_s(G)$. For squarefree monomial ideals the symbolic depth stabilizes at its minimum~\cite{HKTT,NT,SF}. The ordinary limiting depth is $b(G)$ by~\cite{Trung}. Thus $L(G)=\min_{s\ge1}\depth S/I^{(s)}$ and $d_\infty(G)=L(G)-b(G)$.
	
	For a connected graph $C$ with $\depth S_C/I(C)=1$, set $\sigma(C)=0$. Otherwise, let $\sigma(C)$ be the minimum of $\mu(C[U])$ over the sets $U$ of at least two vertices such that $C[U]$ is connected and bipartite and $N_C[U]=V(C)$, with minimum $+\infty$ if no such set exists.
	
	\begin{proposition}\label{prop:5}
		For every $s\ge1$,
		\[
		\depth S/I^{(s)}=c(G)\quad\Longleftrightarrow\quad
		s\ge 1+\sum_C\sigma(C),
		\]
		where $C$ runs over the connected components of $G$. If $L(G)=c(G)$, the right hand side gives the exact index $\sdstab(I)$.
	\end{proposition}
	\begin{proof}
		Take $U$ attaining the lower minimum in \cref{thm:6}, and put $U_C=U\cap V(C)$ for each component $C$. The lower bound in \cref{thm:6} is a minimum of sums with summands
		\[
		\gamma(C[U_C])+\depth\kk[\Delta_{\dis_C(U_C)}]\ge1.
		\]
		If $\depth S/I^{(s)}=c(G)$, then every summand for a minimizing $U$ equals one. When $\depth S_C/I(C)>1$, this forces
		\[
		U_C\ne\varnothing,\qquad \gamma(C[U_C])=1,\qquad N_C[U_C]=V(C).
		\]
		Since $C[U_C]$ has no isolated vertices, $\gamma(C[U_C])=1$ says that it is connected and bipartite. Thus
		\[
		s-1\ge\mu(G[U])
		=\sum_C\mu(C[U_C])\ge\sum_C\sigma(C).
		\]
		Conversely, if $s-1\ge\sum_C\sigma(C)$, take a minimizing set in each component of initial depth greater than one and the empty set in each remaining component. Their union is bipartite and admissible. Every component contributes exactly one to the upper bound in \cref{thm:6}, so $\depth S/I^{(s)}=c(G)$.
	\end{proof}
	
	For a nonsingleton component $C$ with $\depth\kk[\Delta_C]=1$, the complement condition in \cref{thm:3} gives a dominating edge by taking its endpoints in distinct components of the complement. It follows that $\sigma(C)<\infty$ is equivalent to the existence of a connected dominating induced bipartite subgraph for every nonsingleton $C$. The limiting depth one criterion is due to Hien, Lam, and N.~V.~Trung~\cite[Theorems~2.4 and~3.5]{HLT}. Muta and Terai~\cite[Theorem~3.17]{MT} bounded the limiting symbolic depth of $K_{p,p,p}$ with one leaf at each vertex by two for $p\ge2$. No singleton dominates, and every connected dominating induced subgraph must contain each core vertex to dominate its leaf. It therefore contains a triangle. By Proposition~\ref{prop:5}, the limit is exactly two.
	
	For $a\in\mathbb Q_{>0}^V$, let $\mathcal M_a$ be the independent sets of maximum weight $a(M)=\sum_{v\in M}a_v$. Put $C_a=\bigcap_{M\in\mathcal M_a}M$ and let $A_a$ be the matrix with rows $\mathbf1_M$ for $M\in\mathcal M_a$.
	
	\begin{theorem}\label{thm:7}
		The difference $d_s(G)$ is constant for $s\ge\max\{\dstab(I),\sdstab(I)\}$. If $\dstab(I)\ne\sdstab(I)$, this is the least such threshold. Moreover,
		\[
		d_\infty(G)=\min_{a\in\mathbb Q_{>0}^V}\bigl\{|C_a|+\dim\operatorname{aff}\{\mathbf1_M:M\in\mathcal M_a\}\bigr\}-b(G).
		\]
		For $n>0$, the affine dimension in the formula is $\operatorname{rank}_{\mathbb Q} A_a-1$. In particular, the eventual difference is independent of the field. For every graph,
		\[
		c(G)-b(G)\le d_\infty(G)\le i(G)-b(G).
		\]
		The equality cases have the following descriptions.
		\begin{enumerate}[label=\textup{(\roman*)},leftmargin=*]
			\item $d_\infty(G)=0$ if and only if $G$ is bipartite.
			\item $d_\infty(G)=1$ if and only if $G$ has exactly one nonbipartite component, which admits a connected dominating induced bipartite subgraph.
			\item $d_\infty(G)=c(G)-b(G)$ if and only if every nonbipartite component admits a connected dominating induced bipartite subgraph. In this case $\sdstab(I)=1+\sum_C\sigma(C)$.
			\item $d_\infty(G)=i(G)-b(G)$ if and only if every component has a universal vertex.
		\end{enumerate}
	\end{theorem}
	
	We use the symbolic analytic spread $\ell_{\rm sym}(I)=\dim\bigoplus_{s\ge0} I^{(s)}/\mm I^{(s)}$, where $I^{(0)}=S$.
	
	\begin{proof}
		The two depths are constant from $\max\{\dstab(I),\sdstab(I)\}$ onward. If their indices differ, then at the preceding exponent the depth with the larger index differs from its limit, while the other has reached its limit. Hence their difference also differs from its limit at that exponent.
		
		Since $d_\infty(G)=L(G)-b(G)$, it remains to compute $L=L(G)$. When $G$ is edgeless, $L=n$ and the unique maximizing set for any positive weight vector is $V$. The formula follows in this case. Assume $I\ne0$.
		
		\smallskip
		\noindent\textit{Bounded faces of the symbolic polyhedron.}
		We have $L=n-\ell_{\rm sym}(I)$ \cite{HKTT,Var}. By Lewis~\cite[Remark~5.2]{Lewis}, the symbolic analytic spread is one plus the maximum dimension of a bounded face of
		\[
		P=\{x\in\mathbb R_{\ge0}^{V}:x(B)\ge1
		\text{ for every minimal vertex cover }B\text{ of }G\}.
		\]
		Take a rational point $x$ in the relative interior of a bounded face, put $U=\operatorname{supp}(x)$, and let $a=x|_U$. At least one cover equation is active. Otherwise increasing any coordinate in $U$ would give an unbounded ray in the face. A cover of $G$ restricts to a cover of $G[U]$. Conversely, a minimum weight cover of $G[U]$ extends to a cover of $G$ by adjoining $V\setminus U$. Reducing the extension to a minimal cover cannot remove a vertex in $U$, since $a>0$ on $U$ and the cover on $U$ already has minimum weight. Therefore the active cover vectors, restricted to $U$, are precisely the minimum weight cover vectors of $G[U]$, and their weight is one. In particular, $G[U]$ has an edge.
		
		The face is bounded if and only if every coordinate in $U$ occurs in at least one active cover vector. A coordinate that occurs in none gives an unbounded coordinate ray. If it occurs in a cover equation $x(B)=1$, nonnegativity bounds it by one. Since minimum weight covers are complementary to independent sets of maximum weight, this condition says that the latter sets have empty common intersection. Let $d$ be their affine dimension. The cover vectors have the same affine dimension and lie on the hyperplane $a\cdot y=1$, so their linear rank is $d+1$. The active equations on the coordinates in $U$ thus leave a face of dimension $|U|-d-1$. Conversely, if $G[U]$ has an edge and the maximizing sets for $a\in\mathbb Q_{>0}^U$ have empty intersection, normalize the minimum cover weight to one and extend by zero outside $U$. The resulting point determines a bounded face of the same dimension. We have therefore proved
		\[
		L=\min\{n-|U|+d:G[U]\text{ has an edge},\
		a\in\mathbb Q_{>0}^U,\ C_a(G[U])=\varnothing\},
		\]
		where $C_a(G[U])$ is the intersection of the maximizing sets on $U$, and $d$ is their affine dimension.
		
		\smallskip
		\noindent\textit{Homology of the maximizing sets.}
		Let $E$ be a face of the stable set polytope $\operatorname{conv}\{\mathbf1_M:M\in\Delta_H\}$ of a graph $H$, exposed by positive rational weights. Put $C=\bigcap_{\mathbf1_M\in E}M$. Among the nonempty faces of $E$ with the same intersection $C$, choose one of minimum dimension and use it as $E$. A sufficiently small rational perturbation of the exposing weights still has positive coordinates and exposes this subface. Write $d=\dim E$. We show that the sets $M\setminus C$ for vertices $\mathbf1_M$ of $E$ generate a complex with nonzero $\HH_{d-1}$, while a proper subfamily gives zero in that degree.
		
		For $d=0$ the full complex is $\{\varnothing\}$, and the only proper subfamily generates the void complex. For $d\ge1$, the nonempty sets $E_v=E\cap\{x_v=1\}$ for $v\notin C$ are proper faces covering $\partial E$. Indeed, each nonempty proper face has a common label outside $C$ by the minimal choice of $E$. Retain any nonempty subset of the vertices of $E$, and consider the order complex of nonempty proper faces of $E$ containing at least one retained vertex. This order complex is covered by the subcomplexes of chains in the $E_v$. Every nonempty intersection has a greatest face and is therefore a cone. The nerve has a face on a set of labels exactly when some retained vertex belongs to every corresponding $E_v$. Thus the nerve is the complex of the retained sets $M\setminus C$. With all vertices retained, the order complex triangulates the boundary sphere. Omitting a vertex removes at least one simplex of dimension $d-1$ in that triangulation. A nonzero top reduced cycle of a triangulated sphere uses every facet, by the boundary equations along codimension one faces, with the augmentation giving the assertion when $d=1$. The nerve theorem now gives both homology assertions.
		
		\smallskip
		\noindent\textit{Passing to positive weights on \(V\).}
		Start with any positive rational vector on $V$ and take the minimal face just constructed without changing $C$. Clear denominators in its exposing weights and take $s$ to be one more than the minimum cover weight. The symbolic facet description in Lemma~\ref{lem:1} selects exactly the maximizing sets. Their common face $C$ has link with nonzero homology in degree $d-1$. Setting the weights on $C$ equal to zero leaves this link unchanged. By \eqref{eq:2}, $L\le |C|+d$. The passage to a subface did not increase dimension, so the same bound holds for every original positive rational vector.
		
		For the reverse bound, take $U,a$ minimizing the bounded face expression and write $A=V\setminus U$. The maximizing face on $G[U]$ has no proper subface with empty common intersection, since such a face would decrease $d$. Consequently the maximizing sets on $U$ generate a complex with nonzero homology in degree $d-1$. Extend an integral multiple of $a$ by zero on $A$, and take $s$ one more than the minimum cover weight. Write $K$ for the resulting degree complex. Then $K|_U$ is generated by the maximizing sets on $U$, since every maximizing set there extends to a maximal independent set of $G$ with the same weight.
		
		For any simplicial complex $K$, $\HH_j(K|_U)\ne0$ implies that $\HH_j(\lk_KJ)\ne0$ for some $J\subseteq V(K)\setminus U$. Induct on the number of omitted vertices. For an omitted vertex $v$, apply induction to $K-v$ to obtain a nonzero class in the link of some face $J$ in that deletion. If it survives upon reintroducing $v$, the same $J$ works in $K$. Otherwise the Mayer--Vietoris sequence for the deletion and the star of $v$ in $\lk_KJ$ gives a class in $\HH_j(\lk_K(J\cup\{v\}))$ mapping to the chosen class. This proves the assertion.
		
		Apply it with $j=d-1$. By setting the weights on $J$ equal to zero and using \eqref{eq:2}, we get $L\le |J|+d\le |A|+d=L$, so $J=A$. The link at $A$ is generated by the maximizing sets on $U$ that extend independently by $A$. Since its homology in degree $d-1$ is nonzero, the preceding homology assertion implies that every maximizing set extends. Give the vertices of $A$ positive rational weights and keep $a$ on $U$. All unions of $A$ with maximizing sets on $U$ attain both separate maxima, and these are the only full maximizing sets. They have common intersection $A$ and affine dimension $d$, so the objective in the formula is $|A|+d=L$. This proves the reverse bound. For $n>0$ the vectors in $A_a$ have a common strictly positive weight, hence their rank is one more than their affine dimension.
		
		\smallskip
		\noindent\textit{Equality at the limits.}
		The bounds $\depth S/I^{(s)}\ge c(G)$ and $\depth S/I^{(s)}\le i(G)$ give the claimed interval for $L$. For fixed weights, the maximizing family on a disjoint union is the product of the maximizing families on the components. The size of the common intersection and the affine dimension are both additive under this product. The weights can also be minimized independently component by component. Thus
		\[
		d_\infty(G)=\sum_{C\text{ nonbipartite}} L(C),
		\]
		since the ordinary and symbolic limits on a bipartite component are both one. Each term on the right is at least one. This proves (i), and Proposition~\ref{prop:5} gives (ii) and (iii) together with the stated index. Finally, $L=i(G)$ exactly when $\depth S/I^{(s)}=i(G)$ for all $s\ge1$, since $L$ is the minimum of these depths. This is equivalent to (iv) by \cref{thm:4}.
	\end{proof}
	
	\Needspace{7\baselineskip}
	\begin{example}\label{ex:2}
		Let $W$ have core $K_5$ and leaf counts $1,1,3,3,3$. By Example~\ref{ex:1} its symbolic depths are $9,6,4,4,\ldots$. For $s=2$, a nonempty support in \cref{eq:1} has at most three vertices: each component costs at least one, and four terminals in one component cost at least two. Two omitted core vertices leave at least two isolated leaves. The triangle with the largest leaf counts attains ordinary depth two, and the full core gives depth zero for $s\ge3$. Thus the ordinary depths are $9,2,0,0,\ldots$, so $d_s(W)$ stabilizes at $s=2$ and both depths stabilize at $s=3$.
	\end{example}


\begin{thebibliography}{99}
		\raggedright
		\setlength{\itemsep}{0pt}
		\setlength{\parsep}{0pt}
		
		\bibitem{HNTT}
		H.~T.~Hà, H.~D.~Nguyen, N.~V.~Trung, and T.~N.~Trung,
		\emph{Symbolic powers of sums of ideals},
		Math. Z. \textbf{294} (2020), 1499--1520,
		\doi{10.1007/s00209-019-02323-8}.
		
		\bibitem{HKTT}
		L.~T.~Hoa, K.~Kimura, N.~Terai and T.~N.~Trung,
		\emph{Stability of depths of symbolic powers of Stanley--Reisner ideals},
		J. Algebra \textbf{473} (2017), 307--323,
		\doi{10.1016/j.jalgebra.2016.10.036}.
		
		\bibitem{HLT}
		H.~T.~T.~Hien, H.~M.~Lam and N.~V.~Trung,
		\emph{Decreasing behavior of the depth functions of edge ideals},
		J. Algebraic Combin. \textbf{59} (2024), 37--53,
		\doi{10.1007/s10801-023-01278-8}.
		
		\bibitem{HV}
		J.~Herzog and M.~Vladoiu,
		\emph{Squarefree monomial ideals with constant depth function},
		J. Pure Appl. Algebra \textbf{217} (2013), 1764--1772,
		\doi{10.1016/j.jpaa.2012.12.009}.
		
		\bibitem{LTT}
		H.~M.~Lam, N.~V.~Trung, and T.~N.~Trung,
		\emph{A general formula for the index of depth stability of edge ideals},
		Trans. Amer. Math. Soc. \textbf{377} (2024), 8633--8657,
		\doi{10.1090/tran/9212}.
		
		\bibitem{Lewis}
		J.~Lewis, \emph{Limit behavior of the rational powers of monomial ideals},
		J. Algebra Appl. \textbf{22} (2023), 2350069, 17 pp.,
		\doi{10.1142/S021949882350069X}.
		
		\bibitem{MTr}
		N.~C.~Minh and N.~V.~Trung,
		\emph{Cohen--Macaulayness of monomial ideals and symbolic powers of Stanley--Reisner ideals},
		Adv. Math. \textbf{226} (2011), 1285--1306,
		\doi{10.1016/j.aim.2010.08.005}.
		
		\bibitem{MTV}
		N.~C.~Minh, T.~N.~Trung and T.~Vu,
		\emph{Stable value of depth of symbolic powers of edge ideals of graphs},
		Pacific J.~Math. \textbf{329} (2024), 147--164,
		\doi{10.2140/pjm.2024.329.147}.
		
		\bibitem{MV26}
		N.~C.~Minh and T.~Vu,
		\emph{The sequentially Cohen--Macaulay property for powers and symbolic powers of edge ideals}, preprint (2026),
		\href{https://arxiv.org/abs/2612.25750}{arXiv:2612.25750}.
		
		\bibitem{MT}
		Y.~Muta and N.~Terai, \emph{Symbolic depth functions of edge ideals via
			local graph structure}, preprint (2026),
		\href{https://arxiv.org/abs/2610.39630}{arXiv:2610.39630}.
		
		\bibitem{Muta}
		Y.~Muta, \emph{Comparisons between ordinary and symbolic powers of edge
			ideals with respect to regularity and depth}, preprint (2026),
		\href{https://arxiv.org/abs/2609.05945}{arXiv:2609.05945}.
		
		\bibitem{Nam}
		M.~R.~Namiq, \emph{Initially Cohen--Macaulay modules},
		New Math. Nat. Comput. (2026),
		\doi{10.1142/S1793005728500226}.
		
		\bibitem{NT}
		H.~D.~Nguyen and N.~V.~Trung,
		\emph{Depth functions of symbolic powers of homogeneous ideals},
		Invent. Math. \textbf{218} (2019), 779--827,
		\doi{10.1007/s00222-019-00897-y}. Correction, Invent. Math. \textbf{218} (2019), 829--831,
		\doi{10.1007/s00222-019-00925-x}.
		
		\bibitem{RTY}
		G.~Rinaldo, N.~Terai and K.-i.~Yoshida,
		\emph{Cohen--Macaulayness for symbolic power ideals of edge ideals},
		J.~Algebra \textbf{347} (2011), 1--22,
		\doi{10.1016/j.jalgebra.2011.09.007}.
		
		\bibitem{Sebo}
		A.~Seb\H{o}, \emph{Undirected distances and the postman-structure of
			graphs}, J.~Combin. Theory Ser.~B \textbf{49} (1990), no.~1, 10--39,
		\doi{10.1016/0095-8956(90)90062-5}.
		
		\bibitem{SF}
		S.~A.~Seyed Fakhari,
		\emph{Stability of depth and Stanley depth of symbolic powers of
			squarefree monomial ideals}, Proc. Amer. Math. Soc. \textbf{148}
		(2020), 1849--1862,
		\doi{10.1090/proc/14864}.
		
		\bibitem{SF22}
		S.~A.~Seyed Fakhari, \emph{On the depth of symbolic powers of edge ideals of graphs},
		Nagoya Math. J. \textbf{245} (2022), 28--40,
		\doi{10.1017/nmj.2020.27}.
		
		\bibitem{SF24}
		S.~A.~Seyed Fakhari, \emph{Lower bounds for the depth of symbolic powers of edge ideals of graphs},
		J. Algebra \textbf{639} (2024), 422--439,
		\doi{10.1016/j.jalgebra.2023.10.020}.
		
		\bibitem{SVV}
		A.~Simis, W.~V.~Vasconcelos and R.~H.~Villarreal, \emph{On the ideal
			theory of graphs}, J.~Algebra \textbf{167} (1994), 389--416,
		\doi{10.1006/jabr.1994.1192}.
		
		\bibitem{Tak}
		Y.~Takayama, \emph{Combinatorial characterizations of generalized
			Cohen--Macaulay monomial ideals}, Bull.~Math. Soc. Sci. Math. Roumanie
		(N.S.) \textbf{48(96)} (2005), no.~3, 327--344.
		
		\bibitem{Trung}
		T.~N.~Trung, \emph{Stability of depths of powers of edge ideals},
		J.~Algebra \textbf{452} (2016), 157--187,
		\doi{10.1016/j.jalgebra.2016.01.009}.
		
		\bibitem{Var}
		M.~Varbaro, \emph{Symbolic powers and matroids},
		Proc. Amer. Math. Soc. \textbf{139} (2011), 2357--2366,
		\doi{10.1090/S0002-9939-2010-10685-8}.
		
		\bibitem{WL}
		Z.~Wang and D.~Lu, \emph{Depth formulas and monotonicity for powers of
			edge and complementary edge ideals}, preprint (2026),
		\href{https://arxiv.org/abs/2612.10682v1}{arXiv:2612.10682v1}.
	\end{thebibliography}
\end{document}